\documentclass[11pt,reqno]{amsart}
\usepackage[british]{babel}
\usepackage[T1]{fontenc}
\usepackage{lmodern}
\usepackage{amssymb,amsmath,amsthm}
\usepackage{mathtools}
\IfFileExists{dsfont.sty}{\usepackage{dsfont}}{\newcommand{\dsfallback}{}}
\ifdefined\dsfallback\newcommand{\mathds}[1]{\mathbf{#1}}\fi
\usepackage{graphicx}
\usepackage{booktabs,array}
\usepackage{float}
\usepackage{tikz}
\usepackage{pgfplots}
\pgfplotsset{compat=1.17}
\usetikzlibrary{arrows.meta}
\usepackage{xcolor}
\usepackage[a4paper,top=3cm,bottom=3cm,left=2.5cm,right=2.5cm]{geometry}
\usepackage{xurl}
\usepackage[colorlinks=true,linkcolor=blue!50!black,citecolor=green!40!black,urlcolor=blue!50!black]{hyperref}
\usepackage[capitalise,nameinlink]{cleveref}

\numberwithin{equation}{section}
\theoremstyle{plain}
\newtheorem{theorem}{Theorem}[section]
\newtheorem{proposition}[theorem]{Proposition}
\newtheorem{lemma}[theorem]{Lemma}
\newtheorem{corollary}[theorem]{Corollary}
\theoremstyle{definition}
\newtheorem{definition}[theorem]{Definition}
\newtheorem{assumption}[theorem]{Assumption}

\theoremstyle{remark}
\newtheorem{remark}[theorem]{Remark}

\crefname{assumption}{Assumption}{Assumptions}
\crefname{figure}{Figure}{Figures}
\crefname{equation}{}{}
\Crefname{equation}{Equation}{Equations}

\newcommand{\N}{\mathbb N}
\newcommand{\Z}{\mathbb Z}
\newcommand{\R}{\mathbb R}
\renewcommand{\P}{\mathbb P}
\newcommand{\E}{\mathbb E}
\DeclareMathOperator{\Var}{Var}
\newcommand{\abs}[1]{\lvert #1\rvert}
\newcommand{\norm}[1]{\lVert #1\rVert}
\newcommand{\1}{\mathds 1}

\renewcommand{\d}{\mathrm d}

\newcommand{\e}{\mathrm e}
\renewcommand{\c}{\mathrm c}
\newcommand{\iu}{\mathrm i}

\newcommand{\Hom}{\operatorname{Hom}}
\newcommand{\Lvec}{\vec L}
\newcommand{\Fgrad}{\mathcal F^\nabla}
\newcommand{\Ggrad}{\mathcal G^\nabla}
\newcommand{\free}{\mathrm{free}}
\newcommand{\refl}{\mathrm{ref}}
\newcommand{\Dih}{\mathsf D_5}

\begin{document}

\title[Gradient Gibbs measures for random homomorphisms]
{Height-periodic gradient Gibbs measures for random homomorphisms on Cayley trees}

\author{B.~Jahnel}
\address{B.~Jahnel, Institut f\"ur Mathematische Stochastik, Technische Universit\"at Braunschweig, Universit\"atsplatz~2, 38106 Braunschweig, Germany, and Weierstrass Institute for Applied Analysis and Stochastics, Mohrenstra{\ss}e~39, 10117 Berlin, Germany\newline ORCID: \href{https://orcid.org/0000-0002-4212-0065}{0000-0002-4212-0065}}
\email{benedikt.jahnel@tu-braunschweig.de}

\author{C.~K\"ulske}
\address{C.~K\"ulske, Fakult\"at f\"ur Mathematik, Ruhr-Universit\"at Bochum, Postfach 102148, 44721 Bochum, Germany\newline ORCID: \href{https://orcid.org/0000-0001-9975-8329}{0000-0001-9975-8329}}
\email{christof.kuelske@ruhr-uni-bochum.de}

\author{U.~A.~Rozikov}
\address{U.~A.~Rozikov, V.~I.~Romanovskiy Institute of Mathematics, 9 Universitet str., 100174 Tashkent, Uzbekistan; National University of Uzbekistan, 4 Universitet str., 100174 Tashkent, Uzbekistan; Institute for Advanced Study in Mathematics, Harbin Institute of Technology, Harbin 150001, China\newline ORCID: \href{https://orcid.org/0000-0001-9795-2566}{0000-0001-9795-2566}}
\email{rozikovu@yandex.ru}

\begin{abstract}
We study gradient Gibbs measures (GGMs) of the locally uniform random homomorphism model on the Cayley tree of order $k\ge2$, constructed from spatially homogeneous boundary laws that are periodic in the height.
Height periods one to four admit only the constant law, which yields the free GGM.
For period five, the laws that are symmetric about the height origin are constant for $k\in\{2,3\}$, and there are exactly two non-constant ones for $k\ge4$; laws without this symmetry are described by compatibility conditions and dihedral orbits.
For $k=2$ and period eight we give an explicit one-parameter family of positive laws, generically without reflection symmetry.
Two positive height-periodic boundary laws with a common period generate the same GGM if and only if they differ by a positive factor and a cyclic height shift.
For $k\ge4$ this yields two non-free GGMs that are invariant under all tree automorphisms, and for $k=2$ and period eight it yields uncountably many.
These GGMs and the free GGM are pairwise mutually singular on the gradient tail $\sigma$-algebra. Consequently, the measures in their extremal decompositions are mutually singular with that of the free GGM.
Finally, for every positive spatially homogeneous height-periodic boundary law, the height differences along every ray spread and their variance grows linearly. By the uniform localisation result of Lammers and Toninelli, none of these GGMs, and none of their height Gibbs lifts, is extremal.
\end{abstract}


\maketitle

\section{Introduction}\label{sec:intro}

Gibbs measures for models with a finite set of spin values on trees, such as the Ising, Potts, 
finite-spin SOS and hard-core models, have been studied in many works, see for example~\cite{JR24, KR17,KR15,Roz13} and references therein.
If the set of spin values is infinite and non-compact, the analysis is more delicate, and Gibbs measures may not exist at all.
For instance, certain unpinned height models on low-dimensional lattices admit no infinite-volume height Gibbs measures, see for example~\cite{FV18,FS97,Vel06}.
In this situation, random fields of gradients become relevant.
Infinite-volume random fields of gradients satisfying the corresponding DLR equations are called gradient Gibbs measures (GGMs) or Funaki--Spohn states~\cite{FS97}, see~\cite{She03} for a theory of GGMs on lattices.
On trees, GGMs have been studied intensively in recent years, see for example~\cite{AbHeKuMa24,HKLR19,HK21exist,HK21coex,Hen21,KS17,HR22,RH23,Roz22}.

A map from the vertex set of one graph to the vertex set of another graph is a graph homomorphism if it maps edges to edges.
In this paper we consider random graph homomorphisms from the vertex set $V$ of a Cayley tree to $\Z$, that is, random height functions $(h(x))_{x\in V}$ with $\abs{h(y)-h(x)}=1$ for all nearest neighbours $x,y\in V$.
The value $h(x)$ is the height at $x$.
Random graph homomorphisms have been studied on the lattices $\Z^m$ and on more general graphs in~\cite{BHM00,BS00,BYY07,LT24,Lam22,PSY13a,PSY13b,She03}.
Lammers and Toninelli~\cite{LT24} consider the random homomorphism model on irreducible trees, that is, on trees of minimum degree at least three.
They show that the locally uniform graph homomorphism is uniformly localised.
This means that every GGM is the restriction of a Gibbs measure on the product $\sigma$-algebra to the smallest sub-$\sigma$-algebra that makes all differences $h(y)-h(x)$ measurable, and that the variance of $h(x)$ is bounded uniformly over all extremal Gibbs measures, though not over all Gibbs measures, with a bound that is also uniform in the irreducible tree.

We consider the locally uniform random homomorphism model, in which all homomorphisms that agree outside a finite set are equally likely; its transfer weights are $Q(j)=\1\{\abs{j}=1\}$.
It is a prototypical model without parameters, and its appeal lies in this simplicity.
At the same time, its transfer operator is not positive, since $Q$ vanishes away from $\pm1$.
This causes technical issues: results for gradient models with strictly positive transfer weights, such as the existence criterion and the delocalisation result of~\cite{HK21coex}, do not apply directly.

A related but different line of work is that of Abbondandolo and Majer~\cite{AbMa26}, who develop analytical methods, based on homoclinic orbits, to obtain normalisable boundary laws, and hence height Gibbs measures.  Such boundary laws are necessarily not height-periodic (\cref{lem:normalisability}).
Our focus is complementary: we exhibit non-normalisable solutions, namely spatially homogeneous boundary laws that are periodic in the height, together with the GGMs they generate, and we discuss these states in the light of the theory of liftability of Lammers and Toninelli~\cite{LT24}.
We concentrate on explicit solutions and methods.
First, there are reflection-symmetric laws, which come in two types $z^\pm$ for period five and $k\ge4$.  Second, there are laws without any reflection symmetry, and for $k=2$ and period eight exact one-parameter families of them become visible.
In contrast to the low-temperature results of~\cite{HK21coex,HK21exist}, no small parameter is needed to obtain many solutions.
The corresponding GGMs are pairwise mutually singular on the gradient tail $\sigma$-algebra, but none of them is extremal.
To see this we consider  an observable along paths, given by the frequencies of height residues, which distinguishes the measures, and use martingale arguments for a harmonic function of the height process along a ray to prove spreading.

\subsection*{Main results}
Informally, our results are as follows.
\begin{enumerate}
\item For every $k\ge2$, every positive spatially homogeneous boundary law of height period $q\le4$ is constant (\cref{prop:small-periods}). A spectral explanation of the threshold $q=5$ is given in \cref{rem:spectral}.
\item For $q=5$, the normalised laws that are symmetric about the height origin are constant for $k\in\{2,3\}$, and there are exactly two non-constant ones (denoted by $z^-$ and $z^+$) for $k\ge4$ (\cref{prop:symmetric}). Outside this class we parametrise the solutions of a reduced system, derive compatibility conditions and count the compatible parameters via dihedral orbits, but we do not solve the full system (\cref{prop:ns,prop:ns-boundary-laws,prop:cardinality}). For $k=2$ and $q=8$ we give an explicit one-parameter family of positive laws, which generically have no reflection axis (\cref{prop:q8}).
\item Two positive spatially homogeneous boundary laws with a common height period generate the same GGM if and only if they differ by a positive factor and a cyclic height shift (\cref{lem:ident}). For $k\ge4$ this yields two distinct non-free GGMs that are invariant under all tree automorphisms (\cref{thm:symmetric-ggm,thm:ns-ggm}), and for $k=2$ and $q=8$ uncountably many (\cref{cor:binary}).
\item The measures $\nu^{z^+}$, $\nu^{z^-}$ and $\nu_\free$ are pairwise mutually singular on the gradient tail $\sigma$-algebra (\cref{prop:tail-singular}). Hence the decomposition measures in their extremal decompositions are mutually singular (\cref{cor:extremal-decomposition}). The same holds for the GGMs of \cref{cor:binary}.
\item For every height period $q$, every GGM obtained from a positive spatially homogeneous $q$-periodic boundary law spreads along every ray and is not extremal, and neither is any of its height Gibbs lifts (\cref{thm:nonextremal,rem:lifts-nonextremal}); the displacement variance along a ray grows linearly with an explicit coefficient (\cref{cor:diffusivity}).
\end{enumerate}
The results are summarised in \cref{tab:results}.

\begin{table}[ht]
\centering
\small
\renewcommand{\arraystretch}{1.25}
\setlength{\tabcolsep}{5pt}%
\begin{tabular}{|>{\centering\arraybackslash}m{3.25cm}|>{\centering\arraybackslash}m{4.2cm}|*{2}{>{\centering\arraybackslash}m{3.3cm}|}}
\hline
& $k=2$ & $k=3$ & $k\ge4$\\
\hline
$q\le4$ & \multicolumn{3}{c|}{none (\cref{prop:small-periods})}\\
\hline
$q=5$ & \multicolumn{2}{c|}{none from symmetric laws (\cref{prop:symmetric})} & $\nu^{z^+}$ and $\nu^{z^-}$ (\cref{thm:symmetric-ggm})\\
\hline
$q=6$ & none found numerically (\cref{rem:higher-q}) & \multicolumn{2}{c|}{open}\\
\hline
$q=7$ & numerically two, isolated and reflection-symmetric (\cref{rem:higher-q}) & \multicolumn{2}{c|}{open}\\
\hline
$q=8$ & family $\nu^{z^\varphi}$, $\varphi\in[0,\pi/4)$ (\cref{cor:binary}); numerically no others (\cref{rem:higher-q}) & \multicolumn{2}{c|}{open}\\
\hline
\mbox{$q\in\{9,10,11,12,16\}$} & numerically two, isolated and reflection-symmetric (\cref{rem:higher-q}) & \multicolumn{2}{c|}{open}\\
\hline
\end{tabular}
\vspace{\bigskipamount}
\caption{Non-free GGMs generated by positive spatially homogeneous boundary laws of least height period $q$ on the Cayley tree of order $k$. The free GGM $\nu_\free$, generated by the constant law, occurs for every $q$. All listed GGMs are invariant under all tree automorphisms, pairwise mutually singular on $\mathcal T^\nabla$ (\cref{prop:tail-singular}), spread along every ray and are not extremal (\cref{thm:nonextremal}). Entries marked ``numerically'' are based on numerical searches and are not proved.}\label{tab:results}
\end{table}

For the measures constructed below, spreading means that the total increment $\tau_n$ along a ray satisfies $\nu(\tau_n=m)\to0$ for every fixed $m\in\Z$.
Spreading concerns only these local probabilities: the mean of $\tau_n$ is zero, and spreading does not exclude a lift to a height Gibbs measure.
In particular, spreading is compatible with the lifting theorem of~\cite{LT24}, by which every GGM of the model is liftable.
By~\cite{LT24}, all extremal GGMs are localised, and the free GGM is not extremal~\cite[Remark~2.7]{LT24}.
Since $\Ggrad(\kappa)$ is convex, non-extremal GGMs are abundant, and the point of \cref{prop:tail-singular,cor:extremal-decomposition} is that the decomposition measures of the GGMs constructed here are mutually singular with that of $\nu_\free$.
This distinction is proved in \cref{sec:tail}, and non-extremality in \cref{sec:nonextremality}.

\subsection*{Outline}
In \cref{sec:setting} we introduce the model, gradient Gibbs measures and boundary laws.
\Cref{sec:periodic} reduces the boundary-law equation for spatially homogeneous laws to a difference equation and studies its periodic solutions.
In \cref{sec:ggm} we construct and identify the GGMs, and \cref{sec:nonextremality} contains liftability, spreading and non-extremality.
\section{Setting}\label{sec:setting}

\subsection{The Cayley tree, heights and gradients}\label{sec:tree}
Let $k\ge2$ and let $\Gamma^k=(V,L)$ be the Cayley tree of order $k$, so that every vertex has degree $k+1$.
Here $L$ is the set of unoriented edges $\langle x,y\rangle$, and $\Lvec$ contains both orientations $(x,y)$ and $(y,x)$ of every edge.
We write $\partial x$ for the set of neighbours of $x$ and, for a finite set $\Lambda\Subset V$, we introduce
\[
\partial\Lambda\coloneqq\{y\in V\setminus\Lambda\colon\langle x,y\rangle\in L\text{ for some }x\in\Lambda\}
\]
as its external vertex boundary.
Let $d(x,y)$ be the number of edges of the shortest path between $x$ and $y$, and fix a vertex $x^0\in V$.
The set of direct successors of $x$ is $S(x)\coloneqq\{y\in\partial x\colon d(x^0,y)=d(x^0,x)+1\}$.
Thus $\#S(x)=k$ for $x\ne x^0$, whereas $\#S(x^0)=k+1$.

A height configuration is a map $h\colon V\to\Z$.
We write $\Omega\coloneqq\Z^V$ and $\mathcal F$ for the product $\sigma$-algebra.
For an oriented edge $b=(x,y)\in\Lvec$ the gradient along $b$ is $\eta_b\coloneqq h(y)-h(x)$, so that $\eta_{(y,x)}=-\eta_{(x,y)}$.
The gradient $\sigma$-algebra is $\Fgrad\coloneqq\sigma(\eta_b\colon b\in\Lvec)$, the smallest sub-$\sigma$-algebra of $\mathcal F$ that makes all height differences measurable.
For finite $\Lambda$ let
\[
\mathcal T^\nabla_\Lambda\coloneqq\sigma\big(h(y)-h(x)\colon x,y\in V\setminus\Lambda\big)
\]
be the $\sigma$-algebra generated by the gradients outside $\Lambda$ together with the relative heights on $\partial\Lambda$.

\subsection{The random homomorphism model}\label{sec:model}
Following~\cite{LT24}, we now define the model.

\begin{definition}\label{def:hom}
A height configuration $h$ is a \emph{graph homomorphism} if $\abs{h(y)-h(x)}=1$ for every edge $\langle x,y\rangle\in L$.
We write $\Hom(\Gamma^k,\Z)$ for the set of graph homomorphisms on $\Gamma^k$.
\end{definition}

We consider the \emph{locally uniform random homomorphism model}, whose transfer weights are
\begin{equation}\label{eq:transfer}
Q(j)\coloneqq\1\{\abs{j}=1\},\qquad j\in\Z .
\end{equation}
Equivalently, the formal Hamiltonian is $\mathcal H(h)=\sum_{\langle x,y\rangle\in L}\Phi(h(x)-h(y))$ with $\Phi(\pm1)=0$ and $\Phi(j)=+\infty$ otherwise.
More generally, every nearest-neighbour potential $\Phi_{xy}$ with $\Phi_{xy}(1)=\Phi_{xy}(-1)\in\R$ and $\Phi_{xy}(j)=+\infty$ for $j\ne\pm1$ leads to the same specification below, since every edge then contributes a constant factor.

For a configuration $h$ and $\hat h_\Lambda\in\Z^\Lambda$ we write $\hat h_\Lambda h_{\Lambda^\c}$ for the concatenation.
The Gibbsian specification $\kappa=(\kappa_\Lambda)_{\Lambda\Subset V}$ is
\[
\kappa_\Lambda\big(h_\Lambda=\hat h_\Lambda\lvert h\big)\coloneqq\frac{1}{Z_\Lambda(h)}\prod_{\substack{\langle x,y\rangle\in L\colon \{x,y\}\cap\Lambda\ne\emptyset}}Q\big((\hat h_\Lambda h_{\Lambda^\c})(x)-(\hat h_\Lambda h_{\Lambda^\c})(y)\big),
\]
where $Z_\Lambda(h)$ is the sum of the product over all $\hat h_\Lambda\in\Z^\Lambda$. Thus, for $h\in\Hom(\Gamma^k,\Z)$, $\kappa_\Lambda(\cdot\lvert h)$ is the uniform distribution on the homomorphisms that agree with $h$ outside $\Lambda$.

For
$A\in\Fgrad$, the map $h\mapsto\kappa_\Lambda(A\lvert h)$ is
$\Fgrad$-measurable. Hence, for a probability measure $\nu$ on
$(\Omega,\Fgrad)$, we use the measure--kernel notation
\[
(\nu\kappa_\Lambda)(A)
\coloneqq \int_\Omega \kappa_\Lambda(A\lvert h)\,\nu(\mathrm dh),
\qquad A\in\Fgrad .
\]

\begin{remark}\label{rem:hc}
The random homomorphism model is a particular hard-core model on admissible configurations.
Regard $\Z$ as the vertex set of a graph $G$.
A configuration $h\in\Z^V$ is \emph{$G$-admissible} if $\{h(x),h(y)\}$ is an edge of $G$ for all nearest neighbours $x,y\in V$.
The random homomorphism model lives on the $G$-admissible configurations for the one-dimensional lattice $G=\Z$.
For models with other graphs $G$ on the vertex set $\Z$ see~\cite{GRK22,RH23}.
\end{remark}

\begin{definition}\label{def:ggm}
A probability measure $\nu$ on $(\Omega,\Fgrad)$ is a \emph{gradient Gibbs measure} (GGM) of the random homomorphism model if $\nu(\Hom(\Gamma^k,\Z))=1$ and $\nu\kappa_\Lambda=\nu$ for every $\Lambda\Subset V$.

We write $\Ggrad(\kappa)$ for the convex set of all gradient Gibbs measures.
\end{definition}

\begin{definition}[{\cite{LT24}}]\label{def:extremal}
A gradient Gibbs measure is \emph{extremal} if it is trivial on the gradient tail $\sigma$-algebra
\[
\mathcal T^\nabla\coloneqq\mathcal T\cap\Fgrad,\qquad\mathcal T\coloneqq\bigcap_{\Lambda\Subset V}\sigma\big(h(x)\colon x\notin\Lambda\big).
\]
Equivalently, it is an extreme point of $\Ggrad(\kappa)$, see~\cite[Theorem~7.7]{Geo11} applied to the gradient specification~\cite{She03}.
\end{definition}
The hypotheses of~\cite[Theorem~7.7]{Geo11} are satisfied.
Since every antisymmetric edge field on a tree is a gradient field, the map $h\mapsto(\eta_b)_{b\in\Lvec}$ identifies $(\Omega,\Fgrad)$, after fixing an orientation of every edge, with $\Z^L$ and its product $\sigma$-algebra, a standard Borel space.
For $A\in\Fgrad$, the value $\kappa_\Lambda(A\lvert h)$ depends on $h$ only through $h_{\Lambda^\c}$ up to a common shift, so it is $\mathcal T^\nabla_\Lambda$-measurable; and $\kappa_\Lambda(A\lvert\cdot)=\1_A$ for $A\in\mathcal T^\nabla_\Lambda$, since $\kappa_\Lambda$ does not change $h$ outside $\Lambda$.
Thus the gradient kernels are proper with respect to $(\mathcal T^\nabla_\Lambda)_{\Lambda\Subset V}$.
Finally, $\sigma(h(x)\colon x\notin\Lambda)\cap\Fgrad=\mathcal T^\nabla_\Lambda$, because a function of $h_{\Lambda^\c}$ that is invariant under common shifts is a function of the differences $h(y)-h(x^*)$, $y\notin\Lambda$, for a fixed $x^*\notin\Lambda$, hence $\mathcal T^\nabla=\bigcap_{\Lambda\Subset V}\mathcal T^\nabla_\Lambda$.

The aim of this paper is to study GGMs of the random homomorphism model.
We study $q$-height-periodic boundary laws for $q\in\{1,\dots,5\}$ and, for $k=2$, for $q=8$, and construct the corresponding GGMs in \cref{sec:ggm} by the argument of Henning and K\"ulske~\cite{HK21coex}.

\subsection{Boundary laws}\label{sec:boundary-laws}
Boundary laws~\cite{Zac83} describe tree-indexed Markov chain Gibbs measures.

\begin{definition}\label{def:bl}
We define as follows.
\begin{enumerate}
\item A family $\ell=(\ell_{xy})_{(x,y)\in\Lvec}$ of vectors $\ell_{xy}=(\ell_{xy}(i))_{i\in\Z}\in(0,\infty)^\Z$ is a \emph{boundary law} for the transfer weights~\cref{eq:transfer} if for every $(x,y)\in\Lvec$ there is $\lambda_{xy}>0$ with
\begin{equation}\label{eq:bl}
\ell_{xy}(i)=\lambda_{xy}\prod_{z\in\partial x\setminus\{y\}}\sum_{j\in\Z}Q(i-j)\,\ell_{zx}(j),\qquad i\in\Z .
\end{equation}
\item A boundary law $\ell$ is \emph{normalisable} if
\begin{equation}\label{eq:norm}
\sum_{i\in\Z}\prod_{z\in\partial x}\sum_{j\in\Z}Q(i-j)\,\ell_{zx}(j)<\infty\qquad\text{for every }x\in V .
\end{equation}
\item A boundary law $\ell$ is \emph{$q$-height-periodic}, or $q$-periodic, if $\ell_{xy}(i+q)=\ell_{xy}(i)$ for all $(x,y)\in\Lvec$ and $i\in\Z$.
\end{enumerate}
\end{definition}

Normalisable boundary laws, modulo positive rescaling, give consistent tree-indexed Markov chain Gibbs measures, and under the usual non-degeneracy hypotheses this correspondence is one-to-one~\cite{Zac83}.
Since the present transfer weights vanish away from $\pm1$, we verify the constructions below directly.
Height-periodic boundary laws are not normalisable, since the sum in~\cref{eq:normcrit} below is then taken over a periodic positive sequence (\cref{lem:normalisability}).
In~\cite{AbHeKuMa24,GRK22,HKLR19,HK21exist,HK21coex,KS17,Roz22}, non-normalisable height-periodic boundary laws are used to construct GGMs.

\subsection{The boundary-law equation}\label{sec:bl-equation}
For $y\in V$ and $x\in S(y)$, so that $d(x^0,y)=d(x^0,x)-1$, we write
\begin{equation*}
z_{x,i}\coloneqq \ell_{xy}(i),\qquad i\in\Z .
\end{equation*}
We normalise $z_{x,0}=1$.
Then the boundary-law equation~\cref{eq:bl} on $\Hom(\Gamma^k,\Z)$ becomes\footnote{See~\cite[p.~8]{BR19} for the correspondence between boundary laws on edges and functions on vertices.}
\begin{equation}\label{eq:bl-hom}
z_{x,i}=\prod_{y\in S(x)}\frac{z_{y,i-1}+z_{y,i+1}}{z_{y,-1}+z_{y,1}},\qquad i\in\Z\setminus\{0\}.
\end{equation}

\begin{lemma}\label{lem:normalisability}
A positive boundary law $\ell=(\ell_{xy})_{(x,y)\in\Lvec}$ is normalisable if and only if
\begin{equation}\label{eq:normcrit}
\sum_{i\in\Z}\big(\ell_{xy}(i)\,\ell_{yx}(i+1)+\ell_{xy}(i+1)\,\ell_{yx}(i)\big)<\infty\qquad\text{for every }\langle x,y\rangle\in L .
\end{equation}
\end{lemma}
\begin{proof}
Let $Z_x\in(0,\infty]$ be the sum in~\cref{eq:norm}.
By~\cref{eq:bl}, summation of non-negative terms gives
\[
\lambda_{xy}Z_x=\sum_{i,j\in\Z}\ell_{xy}(i)\,Q(i-j)\,\ell_{yx}(j)=\sum_{i\in\Z}\big(\ell_{xy}(i)\,\ell_{yx}(i+1)+\ell_{xy}(i+1)\,\ell_{yx}(i)\big).
\]
Hence normalisability is equivalent to~\cref{eq:normcrit}.
\end{proof}

\begin{remark}\label{rem:l1}
If $\sum_{i\in\Z}\ell_{xy}(i)<\infty$ for every $(x,y)\in\Lvec$, then $\ell$ is normalisable.
Indeed, the sum in~\cref{eq:normcrit} is bounded by $\sum_{i\in\Z}\big(\ell_{xy}(i)^2+\ell_{yx}(i)^2\big)$, which is finite since summable sequences are square-summable, and \cref{lem:normalisability} applies.
\end{remark}

\begin{remark}\label{rem:free}
The constant family $z_{x,i}=1$ solves~\cref{eq:bl-hom}.
After one orientation of each edge has been fixed, the resulting free GGM $\nu_\free$ has independent increments that are uniformly distributed on $\{-1,1\}$, and it is invariant under all tree automorphisms.
\end{remark}
\section{Spatially homogeneous boundary laws and periodic solutions}\label{sec:periodic}

\subsection{Reduction to a non-linear second-order difference equation}\label{sec:reduction}
\begin{assumption}\label{ass:homog}
There is $z=(z_i)_{i\in\Z}\in(0,\infty)^\Z$ with $z_0=1$ such that $z_{x,i}=z_i$ for all $x\ne x^0$ and $i\in\Z$.
\end{assumption}

Under \cref{ass:homog}, equation~\cref{eq:bl-hom} becomes
\begin{equation}\label{eq:homog}
z_i=\Big(\frac{z_{i-1}+z_{i+1}}{z_{-1}+z_1}\Big)^k,\qquad i\in\Z\setminus\{0\}.
\end{equation}
For $i=0$ the equation holds by the choice of the denominator.
We write
\begin{equation}\label{eq:theta}
\vartheta\coloneqq z_{-1}+z_1>0 .
\end{equation}
Given $z_{-1},z_1>0$ and $z_0=1$, the sequence is determined by the forward recursion
\begin{equation}\label{eq:forward}
z_{i+1}=\vartheta z_i^{1/k}-z_{i-1},\qquad i\in\N_0,
\end{equation}
and in the backward direction by
\begin{equation*}
z_{i-1}=\vartheta z_i^{1/k}-z_{i+1}.
\end{equation*}
The boundary-law problem is to choose $z_{-1},z_1>0$ such that the resulting bi-infinite sequence is strictly positive.
For the periodic solutions considered below, the cyclic equations ensure positivity and consistency in both directions.

\begin{lemma}\label{lem:summability}
Let $z=(z_i)_{i\in\Z}$ be a positive solution of~\cref{eq:homog} with $z_0=1$. Then
\begin{equation}\label{eq:summability}
\sum_{i\in\Z}z_iz_{i+1}<\infty\quad\Longleftrightarrow\quad\sum_{i\in\Z}z_i^{1+1/k}<\infty .
\end{equation}
\end{lemma}

\begin{proof}
The homogeneous summability criterion is also discussed in~\cite[p.~8]{HKLR19}.
The following direct proof avoids subtracting possibly divergent series.
Multiplying $\vartheta z_i^{1/k}=z_{i-1}+z_{i+1}$ by $z_i$ gives $\vartheta z_i^{1+1/k}=z_iz_{i+1}+z_iz_{i-1}$.
Summation over $i\in\Z$ yields the identity
\[
\vartheta\sum_{i\in\Z}z_i^{1+1/k}=2\sum_{i\in\Z}z_iz_{i+1}
\]
in $[0,\infty]$, which proves~\cref{eq:summability}.
\end{proof}

The family with $\ell_{xy}\coloneqq z$ for all $(x,y)\in\Lvec$ is a full boundary law, since every vertex has exactly $k$ neighbours other than a given one.
By \cref{lem:normalisability} with both opposite messages equal to $z$ and by \cref{lem:summability}, such a law is normalisable if and only if $\sum_iz_i^{1+1/k}<\infty$, which forces $z_i\to0$ as $\abs{i}\to\infty$.
In particular, periodic solutions are never normalisable.

\subsection{Periodic solutions}\label{sec:periodic-solutions}
Let $q\in\N$.
We study positive $q$-periodic solutions of~\cref{eq:homog}, see \cref{def:bl}, for small values of $q$.

\begin{proposition}\label{prop:small-periods}
Let $k\ge2$ and $q\in\{1,2,3,4\}$.
Every positive $q$-periodic solution of~\cref{eq:homog} with $z_0=1$ is constant, $z_i=1$ for all $i\in\Z$.
\end{proposition}

\begin{proof}
All solutions below are strictly positive.

\emph{Case $q=1$.} The only solution is $z_i=1$.

\emph{Case $q=2$.} Since $z_0=1$, a $2$-periodic solution has the form $(\dots,a,1,a,1,\dots)$ with $a>0$, and~\cref{eq:forward} gives $1=2a\cdot a^{1/k}-1$, that is, $a^{1+1/k}=1$.
Hence $a=1$.

\emph{Case $q=3$.} A $3$-periodic solution has the form $(\dots,a,1,b,a,1,b,\dots)$, where $a,b>0$ satisfy
\begin{equation*}
a=(a+b)\,b^{1/k}-1,\qquad 1=(a+b)\,a^{1/k}-b .
\end{equation*}
Let $\alpha\coloneqq a^{1/k}$ and $\beta\coloneqq b^{1/k}$.

Subtracting the second equation from the first gives $a-b=(a+b)(\beta-\alpha)$, that is,
\[
(\beta-\alpha)\Big(a+b+\sum_{i=0}^{k-1}\alpha^i\beta^{k-i-1}\Big)=0,
\]
hence $a=b$.
Consequently, $2\alpha^{k+1}-\alpha^k-1=0$, that is, $(\alpha-1)\big(2\alpha^k+\sum_{i=0}^{k-1}\alpha^i\big)=0$.
Thus $\alpha=1$ and $a=b=1$.

\emph{Case $q=4$.} A $4$-periodic solution has the form $(\dots,a,1,b,c,a,1,b,c,\dots)$, where $a,b,c>0$ satisfy
\[
c=(a+b)\,b^{1/k}-1,\qquad a=(a+b)\,c^{1/k}-b,\qquad 1=(a+b)\,a^{1/k}-c .
\]
With $\alpha\coloneqq a^{1/k}$, $\beta\coloneqq b^{1/k}$ and $\gamma\coloneqq c^{1/k}$ this reads
\[
\alpha=\frac{1+\gamma^k}{\alpha^k+\beta^k},\qquad\beta=\frac{1+\gamma^k}{\alpha^k+\beta^k},\qquad\gamma=\frac{\alpha^k+\beta^k}{\alpha^k+\beta^k}=1 .
\]
Hence $\alpha=\beta$ and $\gamma=1$, so the first equation gives $\alpha=1/\alpha^k$, i.e., $\alpha=1$, and $a=b=c=1$.
\end{proof}

\begin{remark}[Spectral explanation of the threshold]\label{rem:spectral}
The role of $q$ can be understood through the spectrum of the cyclic nearest-neighbour operator.
Let $z$ be a positive $q$-periodic solution of~\cref{eq:homog}; all indices are taken modulo $q$.
Let $\bar z\coloneqq q^{-1}\sum_{i=0}^{q-1}z_i$ and $w_i\coloneqq z_i-\bar z$, so that $\sum_iw_i=0$.
Expanding the products and using $\sum_iz_i=q\bar z$ gives
\[
\sum_{i,j=0}^{q-1}(z_i-z_j)\big(z_i^{1/k}-z_j^{1/k}\big)=2q\sum_{i=0}^{q-1}z_iz_i^{1/k}-2\Big(\sum_{i=0}^{q-1}z_i\Big)\Big(\sum_{i=0}^{q-1}z_i^{1/k}\Big)=2q\sum_{i=0}^{q-1}w_iz_i^{1/k}.
\]
Every summand on the left-hand side is non-negative because $x\mapsto x^{1/k}$ is strictly increasing.
If $z$ is not constant, at least one summand is strictly positive, so $\sum_iw_iz_i^{1/k}>0$.
On the other hand, multiplying $\vartheta z_i^{1/k}=z_{i-1}+z_{i+1}$ by $w_i$ and summing gives
\begin{equation}\label{2v}
\vartheta\sum_iw_iz_i^{1/k}=2\sum_iw_iw_{i+1},
\end{equation}
because the terms containing $\bar z$ vanish and $\sum_iw_iw_{i-1}=\sum_iw_iw_{i+1}$ by cyclic reindexing.

To determine the sign of the quadratic form, let $\zeta\coloneqq\e^{2\pi\iu/q}$ and $\widehat w_m\coloneqq q^{-1/2}\sum_{j=0}^{q-1}w_j\zeta^{-mj}$ for $0\le m<q$.
The inverse formula $w_j=q^{-1/2}\sum_m\widehat w_m\zeta^{mj}$ and Parseval's identity $\sum_ju_j\overline{v_j}=\sum_m\widehat u_m\overline{\widehat v_m}$ follow from the orthogonality relation $\sum_{j=0}^{q-1}\zeta^{(m-n)j}=q\1\{m\equiv n\bmod q\}$.
Since $\sum_jw_j=0$, we have $\widehat w_0=0$.
For the cyclic shift $(\mathsf Rw)_j\coloneqq w_{j+1}$ a change of index gives $\widehat{\mathsf Rw}_m=\zeta^m\widehat w_m$.
Since $w$ is real, Parseval's identity yields
\[
\sum_{j=0}^{q-1}w_jw_{j+1}=\sum_{m=0}^{q-1}\zeta^{-m}\abs{\widehat w_m}^2=\sum_{m=1}^{q-1}\cos(2\pi m/q)\,\abs{\widehat w_m}^2,
\]
where the last step takes real parts and uses $\widehat w_0=0$.
For $q=2$ the only cosine is $-1$, for $q=3$ both cosines equal $-1/2$, and for $q=4$ they are $0,-1,0$.
Thus the quadratic form is non-positive for $q\in\{2,3,4\}$, which contradicts the strictly positive 
left-hand side of (\ref{2v}) unless $z$ is constant.
This gives a second proof of \cref{prop:small-periods}.

At $q=5$ a positive non-constant Fourier mode first appears, since $\cos(2\pi/5)=(\sqrt5-1)/4>0$, and the obstruction disappears.
Below we show that, for every integer $k\ge4$, period five admits two distinct non-constant positive boundary laws in addition to the constant one.
Together with \cref{prop:small-periods}, five is therefore the smallest least period of a non-constant positive solution.
\end{remark}

\subsection{Period five}\label{sec:period-five}
For $k\ge4$ we construct non-constant positive $5$-periodic solutions.
A $5$-periodic sequence has the form $(\dots,a,1,b,c,d,a,1,b,c,d,\dots)$.
With $\alpha\coloneqq a^{1/k}$, $\beta\coloneqq b^{1/k}$, $\gamma\coloneqq c^{1/k}$ and $\delta\coloneqq d^{1/k}$ the system (\ref{eq:homog}) reads
\begin{equation}\label{eq:five}
\alpha=\frac{1+\delta^k}{\alpha^k+\beta^k},\qquad\beta=\frac{1+\gamma^k}{\alpha^k+\beta^k},\qquad\gamma=\frac{\beta^k+\delta^k}{\alpha^k+\beta^k},\qquad\delta=\frac{\alpha^k+\gamma^k}{\alpha^k+\beta^k}.
\end{equation}
This system is the fixed-point equation $\Psi(x)=x$ for $x=(\alpha,\beta,\gamma,\delta)$ and the map $\Psi\colon(0,\infty)^4\to(0,\infty)^4$,
\[
\Psi(\alpha,\beta,\gamma,\delta)\coloneqq\frac{1}{\alpha^k+\beta^k}\big(1+\delta^k,\ 1+\gamma^k,\ \beta^k+\delta^k,\ \alpha^k+\gamma^k\big).
\]
The point $p\coloneqq(1,1,1,1)$ is a fixed point of $\Psi$.

\begin{proposition}\label{prop:instability}
Let $k\ge2$ be an integer.
Then the fixed point $p$ of $\Psi$ is Lyapunov unstable.
\end{proposition}

\begin{proof}
Direct differentiation gives
\[
D\Psi(p)=\frac k2\begin{pmatrix}-1&-1&0&1\\-1&-1&1&0\\-1&0&0&1\\0&-1&1&0\end{pmatrix}.
\]
The vector $v\coloneqq\big(1,1,(3-\sqrt5)/2,(3-\sqrt5)/2\big)^{\mathsf T}$ satisfies $D\Psi(p)v=-k(1+\sqrt5)v/4$, and $k(1+\sqrt5)/4>1$ for $k\ge2$.
Since $\Psi$ is continuously differentiable near $p$ and $D\Psi(p)$ has an eigenvalue of modulus greater than one, $p$ is Lyapunov unstable by~\cite[Chapter~4]{Ela05}.
\end{proof}

\begin{remark}\label{rem:instability}
Instability alone does not imply the existence of further fixed points.
Their existence is established separately in \cref{prop:symmetric}.
Instability holds for every $k\ge2$, whereas non-constant symmetric solutions exist only for $k\ge4$.
\end{remark}

System~\cref{eq:five} implies
\begin{equation}\label{eq:reduced}
\alpha-\beta=\frac{\delta^k-\gamma^k}{\alpha^k+\beta^k},\qquad\delta-\gamma=\frac{\alpha^k-\beta^k+\gamma^k-\delta^k}{\alpha^k+\beta^k}.
\end{equation}
We call~\cref{eq:reduced} the \emph{reduced system}.
\subsubsection*{The symmetric class}
\begin{figure}[H]
\centering
\includegraphics[width=5.5cm]{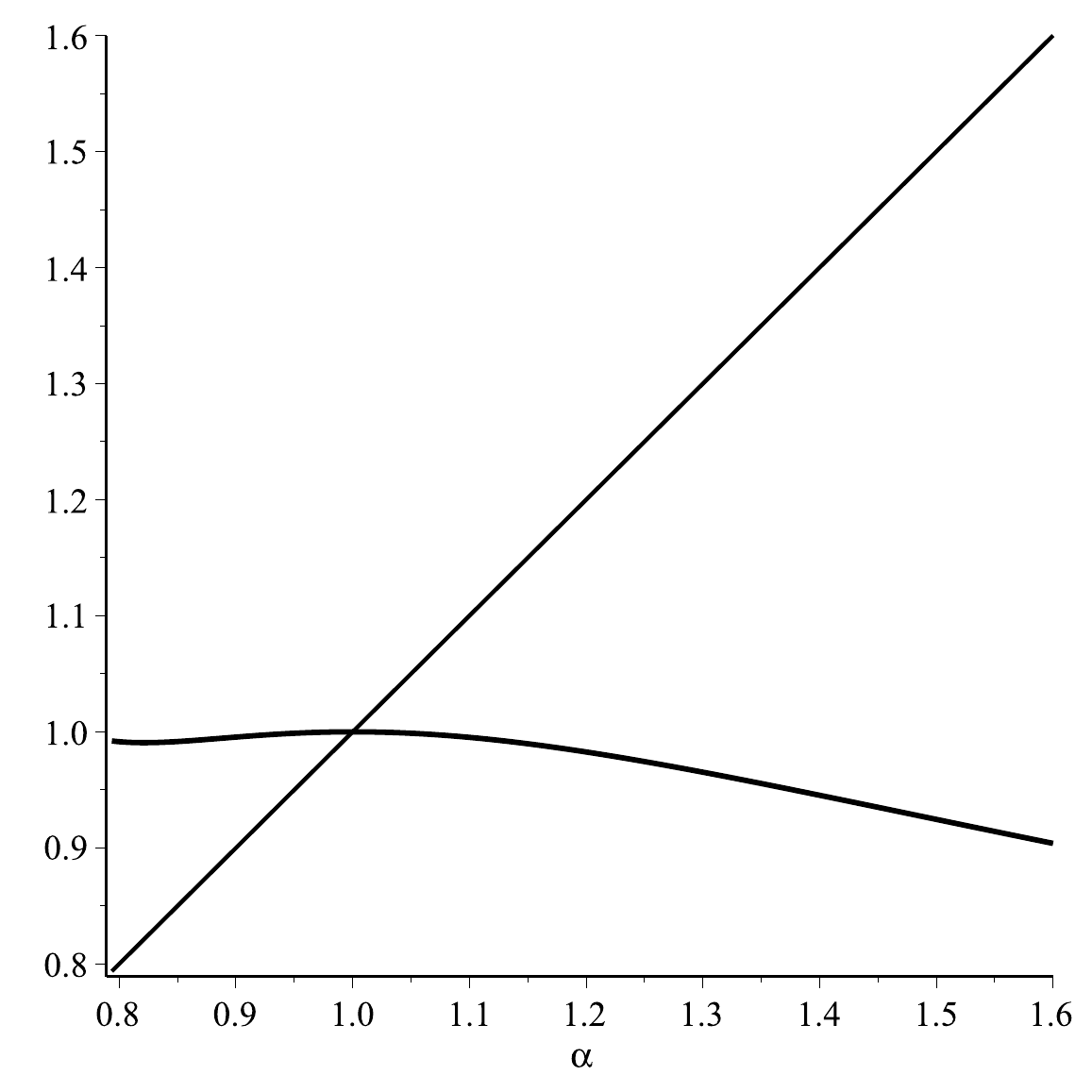}\quad
\includegraphics[width=5.5cm]{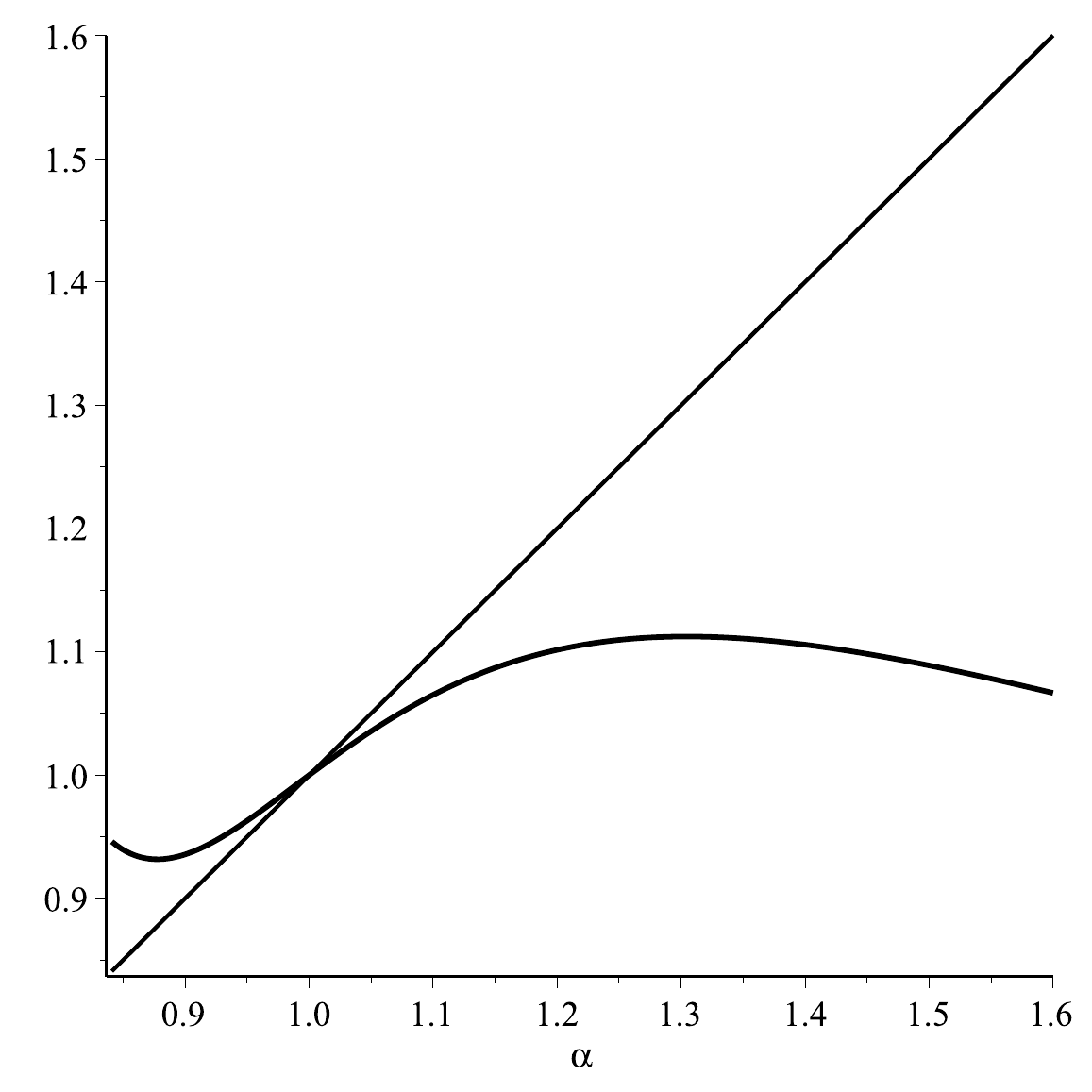}
\caption{The graphs of $g_2$ on $(2^{-1/3},1.6)$ (left) and of $g_3$ on $(2^{-1/4},1.6)$ (right), together with the identity. In both cases the fixed point $1$ is attracting.}\label{fig:g23}
\end{figure}

\begin{figure}[H]
\centering
\includegraphics[width=5.5cm]{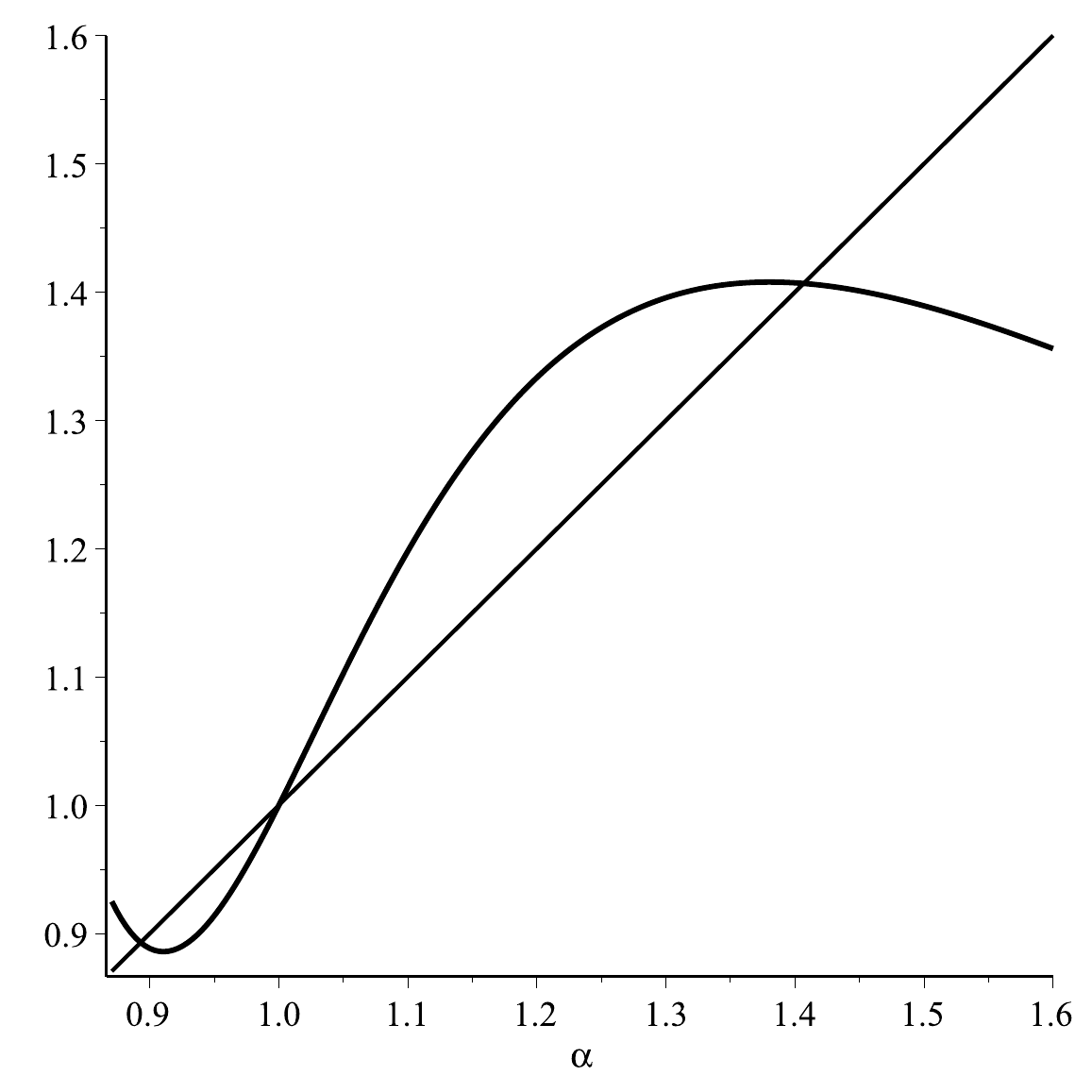}\quad
\includegraphics[width=5.5cm]{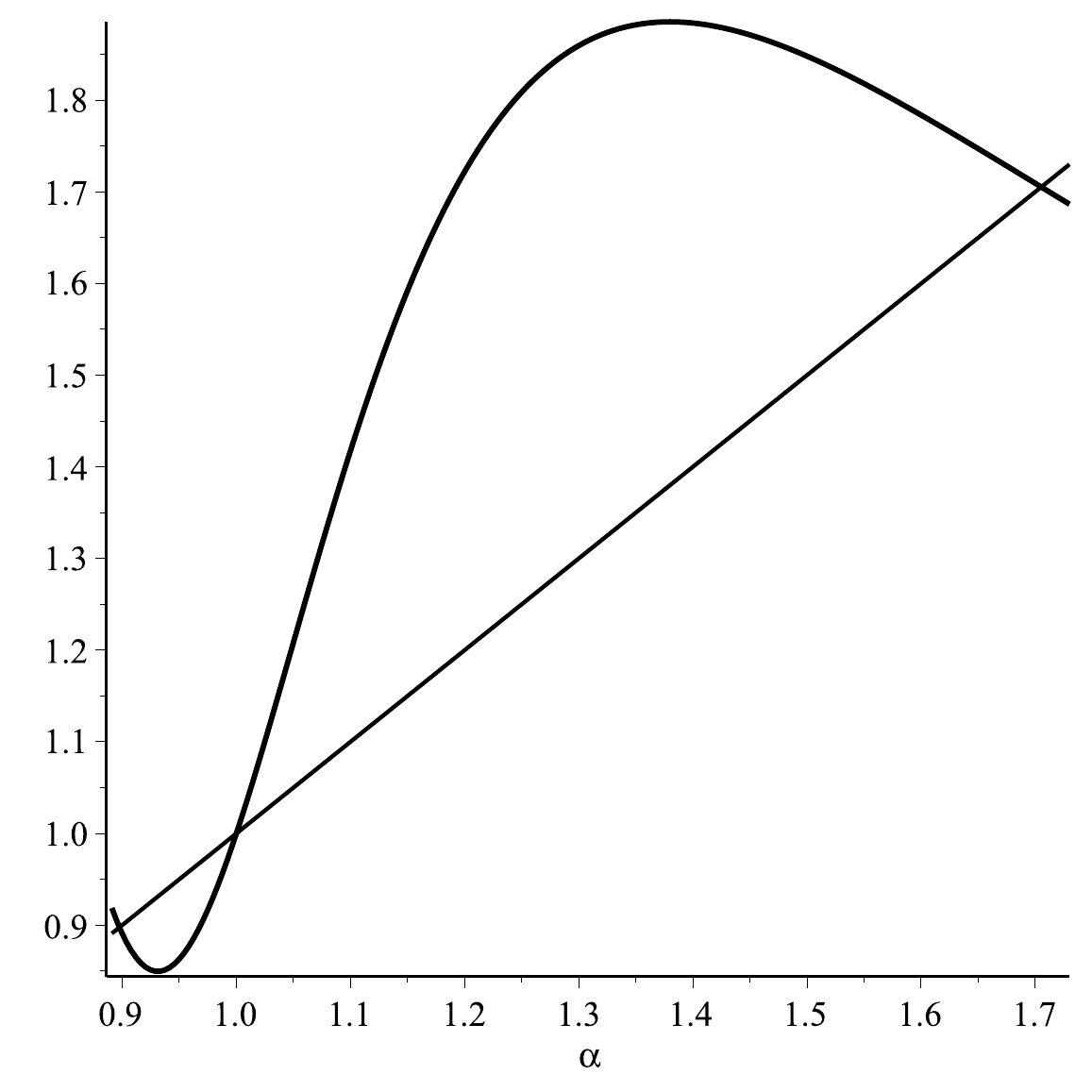}
\caption{The graphs of $g_4$ on $(2^{-1/5},1.6)$ (left) and of $g_5$ on $(2^{-1/6},1.73)$ (right), together with the identity. The fixed point $1$ is repelling, and two further fixed points appear.}\label{fig:g45}
\end{figure}

The reduced system~\cref{eq:reduced} holds whenever
\begin{equation}\label{eq:symclass}
\alpha=\beta,\qquad\delta=\gamma .
\end{equation}
The set $I\coloneqq\{(\alpha,\beta,\gamma,\delta)\in(0,\infty)^4\colon\alpha=\beta,\ \delta=\gamma\}$ satisfies $\Psi(I)\subset I$.
Under~\cref{eq:symclass}, system~\cref{eq:five} becomes
\[
\alpha=\frac{1+\delta^k}{2\alpha^k},\qquad\delta=\frac{\alpha^k+\delta^k}{2\alpha^k}.
\]
The first equation gives
\begin{equation}\label{eq:dk}
\delta^k=2\alpha^{k+1}-1,\qquad\alpha\in(2^{-1/(k+1)},\infty),
\end{equation}
and then the second equation gives
\begin{equation}\label{eq:delta}
\delta=\frac{2\alpha^{k+1}+\alpha^k-1}{2\alpha^k}.
\end{equation}
Consequently,~\cref{eq:dk} becomes
\begin{equation*}
\alpha=g_k(\alpha)\coloneqq\frac{(2\alpha^k)^k+(2\alpha^{k+1}+\alpha^k-1)^k}{(2\alpha^k)^{k+1}},\qquad\alpha\in(2^{-1/(k+1)},\infty).
\end{equation*}
For every $k\ge2$, $\alpha=1$ is a fixed point of $g_k$; see \Cref{fig:g23,fig:g45}.


The $5$-periodic solutions in the symmetric class have the form
\begin{equation}\label{eq:symform}
(\dots,a,1,a,c,c,a,1,a,c,c,\dots).
\end{equation}

\begin{proposition}\label{prop:symmetric}
Let $k\ge2$ be an integer.
Among the normalised $5$-periodic solutions satisfying~\cref{eq:symclass}, the constant solution is the only one for $k\in\{2,3\}$, whereas there are exactly two non-constant solutions for $k\ge4$.
\end{proposition}

\begin{proof}
Let $\xi_k\coloneqq2^{-1/(k+1)}$ and define, for $x>\xi_k$,
\[
f_k(x)\coloneqq x+\frac12-\frac{1}{2x^k},\qquad E_k(x)\coloneqq f_k(x)^k-2x^{k+1}+1 .
\]
Since $f_k(\xi_k)=1/2$ and $f_k'>0$, we have $f_k>0$ on $(\xi_k,\infty)$.
Moreover $g_k(x)-x=E_k(x)/(2x^k)$.
By~\cref{eq:delta,eq:dk}, the solutions in the normalised symmetric class therefore correspond one-to-one to the zeros of $E_k$ in $(\xi_k,\infty)$: each zero determines $\alpha=x$ and $\delta=f_k(x)$, and the zero $x=1$ gives the constant solution.

Let $k\ge4$. A direct calculation gives
\[
E_k(\xi_k)=2^{-k}>0,\qquad E_k(1)=0,\qquad E_k'(1)=\frac{k^2-2k-4}{2}>0,
\]
and $E_k(x)\to-\infty$ as $x\to\infty$. 
Thus $E_k$ is negative immediately to the left of $1$ and positive immediately to the right of $1$.
The intermediate value theorem yields two further zeros $x_-$ and $x_+$ with $\xi_k<x_-<1<x_+$.

To exclude further zeros, let $t\coloneqq1/x\in(0,2^{1/(k+1)})$ and
\[
F_k(t)\coloneqq1+\frac t2-\frac{t^{k+1}}{2},\qquad \Upsilon_k(t)\coloneqq t\,F_k(t)^{k-1}\Big(1+\frac k2t^{k+1}\Big).
\]
On this interval $F_k(t)=f_k(x)/x>0$.
Differentiation gives
\begin{equation}\label{eq:EkLk}
\frac{E_k'(x)}{x^k}=k\Upsilon_k(1/x)-2(k+1),\qquad \Upsilon_k'(t)=F_k(t)^{k-2}\Theta_k(t),
\end{equation}
where
\[
\Theta_k(t)\coloneqq1+\frac k2t+kt^{k+1}+\frac{k(2k+1)}{4}t^{k+2}-\frac{k(k^2+k+1)}{4}t^{2k+2}.
\]
The function
\[
\frac{\Theta_k(t)}{t^{2k+2}}=t^{-2k-2}+\frac k2t^{-2k-1}+kt^{-k-1}+\frac{k(2k+1)}{4}t^{-k}-\frac{k(k^2+k+1)}{4}
\]
is strictly decreasing on $(0,\infty)$, tends to $+\infty$ as $t\downarrow0$, and has a negative limit as $t\to\infty$.
Hence $\Theta_k$ has exactly one positive zero, at which it changes sign from positive to negative.
Since $F_k>0$ on the admissible interval, $\Upsilon_k$ is there either monotone or first strictly increasing and then strictly decreasing.
Thus $\Upsilon_k(t)=2(k+1)/k$ has at most two solutions.
By~\cref{eq:EkLk}, $E_k'$ has at most two zeros on $(\xi_k,\infty)$, and Rolle's theorem implies that $E_k$ has at most three zeros there.
The zeros $x_-$, $1$ and $x_+$ therefore exhaust all possibilities.

Let $k\in\{2,3\}$ and $\widehat E_k(x)\coloneqq2^kx^{k^2}E_k(x)$, which is a polynomial.
Factoring out $x-1$ gives $\widehat E_k(x)=(x-1)R_k(x)$ with
\[
\begin{aligned}
R_2(x)&=-1-x+x^2+5x^3-4x^5-8x^6,\\
R_3(x)&=1+x+x^2-2x^3-8x^4-8x^5-5x^6+7x^7+19x^8+10x^9+4x^{10}-8x^{11}-16x^{12}.
\end{aligned}
\]
The signs of these factors follow from the exact identities
\[
\begin{aligned}
4^6R_2\Big(\frac{3+t}{4}\Big)&=-5944-8992t-10904t^2-5440t^3-1320t^4-160t^5-8t^6,\\
5^{12}R_3\Big(\frac{4+t}{5}\Big)&=-281326891-118579953t-67695891t^2-105542730t(t-1)^2-260592920t^4\\
&\quad-169777328t^5-61528409t^6-14465453t^7-2321045t^8-255230t^9-18556t^{10}\\
&\quad-808t^{11}-16t^{12},
\end{aligned}
\]
whose right-hand sides are negative for $t\ge0$.
Since $\xi_2>3/4$ and $\xi_3>4/5$, we obtain $R_k(x)<0$ for $x>\xi_k$ and $k\in\{2,3\}$.
Thus $x=1$ is the only admissible zero of $E_k$, which gives $\alpha=\delta=1$ and the constant solution.
Every non-constant solution constructed above is $5$-periodic.
\end{proof}

\subsubsection*{Outside the symmetric class}
By the first equation in~\cref{eq:reduced}, $\alpha=\beta$ holds if and only if $\delta=\gamma$.
We now consider the case where~\cref{eq:symclass} fails.

\begin{definition}\label{def:ra}
For $t>0$ let $P_k^\pm(t)\coloneqq(t+1)^k\pm t^k$.
For $u,v>0$ let $r=r_k(u,v)>0$ be the unique positive solution of $r^k(1+r)=P_k^-(u)/P_k^-(v)$, and let
\[
\chi=\chi_k(u,v)\coloneqq\frac{P_k^-(u)}{(1+r)P_k^+(u)}.
\]
\end{definition}

\begin{proposition}\label{prop:ns} Let $k>1$.
The strictly positive solutions of~\cref{eq:reduced} with $\alpha\ne\beta$ are exactly the tuples
\[
\chi\big(u+1,\,u,\,rv,\,r(v+1)\big)\qquad\text{and}\qquad\chi\big(u,\,u+1,\,r(v+1),\,rv\big),
\]
where $u,v>0$ are arbitrary and $r=r_k(u,v)$, $\chi=\chi_k(u,v)$ are as in \cref{def:ra}.
\end{proposition}
\begin{proof}
In accordance with~\cref{eq:theta}, where $z_{-1}=\alpha^k$ and $z_1=\beta^k$, we write $\vartheta=\alpha^k+\beta^k>0$.
The two equations in~\cref{eq:reduced} are equivalent to
\begin{equation}\label{eq:ns-diff}
(\alpha-\beta)\vartheta=\delta^k-\gamma^k,\qquad\big((\alpha-\beta)+(\delta-\gamma)\big)\vartheta=\alpha^k-\beta^k .
\end{equation}
Since $t\mapsto t^k$ is strictly increasing on $(0,\infty)$, the first identity implies that $\alpha-\beta$ and $\delta-\gamma$ have the same non-zero sign.
The system is invariant under the simultaneous interchange
\begin{equation}\label{eq:swap}
(\alpha,\beta,\gamma,\delta)\longmapsto(\beta,\alpha,\delta,\gamma).
\end{equation}
It therefore suffices to consider $\alpha>\beta$ and $\delta>\gamma$.
Let $x\coloneqq\alpha-\beta>0$, $y\coloneqq\delta-\gamma>0$, $u\coloneqq\beta/x$, $v\coloneqq\gamma/y$ and $r\coloneqq y/x$.
Then $u,v,r>0$ and $(\alpha,\beta,\gamma,\delta)=x(u+1,u,rv,r(v+1))$.
We obtain $\vartheta=x^kP_k^+(u)$, $\alpha^k-\beta^k=x^kP_k^-(u)$ and $\delta^k-\gamma^k=x^kr^kP_k^-(v)$.
Substitution into~\cref{eq:ns-diff} gives $xP_k^+(u)=r^kP_k^-(v)$ and $x(1+r)P_k^+(u)=P_k^-(u)$.
Consequently $r^k(1+r)=P_k^-(u)/P_k^-(v)$ and $x=P_k^-(u)/((1+r)P_k^+(u))=\chi$.
Thus every solution with $\alpha>\beta$ has the first stated form.

Conversely, let $u,v>0$.
Since $P_k^-(u),P_k^-(v)>0$ and $r\mapsto r^k(1+r)$ is a continuous increasing bijection of $(0,\infty)$, \cref{def:ra} determines unique $r,\chi>0$ with $\chi P_k^+(u)=r^kP_k^-(v)$ and $\chi(1+r)P_k^+(u)=P_k^-(u)$.
For $(\alpha,\beta,\gamma,\delta)\coloneqq\chi(u+1,u,rv,r(v+1))$ these identities give
\begin{align*}
(\alpha-\beta)\vartheta&=\chi^{k+1}P_k^+(u)=\chi^kr^kP_k^-(v)=\delta^k-\gamma^k,\\
\big((\alpha-\beta)+(\delta-\gamma)\big)\vartheta&=\chi^{k+1}(1+r)P_k^+(u)=\chi^kP_k^-(u)=\alpha^k-\beta^k .
\end{align*}
Hence~\cref{eq:ns-diff}, and therefore~\cref{eq:reduced}, holds.
Applying~\cref{eq:swap} gives the second family and exhausts the solutions with $\alpha<\beta$.
\end{proof}

\begin{proposition}\label{prop:ns-boundary-laws}
Let $k\ge2$ be an integer and let $u,v>0$, with $r$ and $\chi$ as in \cref{def:ra}.
Either tuple in \cref{prop:ns} satisfies the full system~\cref{eq:five} if and only if
\begin{align}
\chi^{k+1}uP_k^+(u)&=1+\chi^kr^kv^k,\label{eq:compat1}\\
\chi rvP_k^+(u)&=u^k+r^k(v+1)^k.\label{eq:compat2}
\end{align}
For every such parameter pair, the first tuple yields the positive normalised $5$-periodic boundary law
\begin{equation}\label{eq:ns-law}
(z_0,z_1,z_2,z_3,z_4)=\big(1,\,(\chi u)^k,\,(\chi rv)^k,\,(\chi r(v+1))^k,\,(\chi(u+1))^k\big),
\end{equation}
and the second tuple yields its reflection $z^\refl_i\coloneqq z_{-i}$, with indices modulo $5$.
\end{proposition}

\begin{proof}
Consider first $(\alpha,\beta,\gamma,\delta)=\chi(u+1,u,rv,r(v+1))$ and $\vartheta=\alpha^k+\beta^k=\chi^kP_k^+(u)$.
System~\cref{eq:five} is equivalent to
\begin{equation}\label{eq:ns-full}
\vartheta\alpha=1+\delta^k,\qquad\vartheta\beta=1+\gamma^k,\qquad\vartheta\gamma=\beta^k+\delta^k,\qquad\vartheta\delta=\alpha^k+\gamma^k .
\end{equation}
In this parametrisation, \cref{eq:compat1} is the equation $\vartheta\beta=1+\gamma^k$, and \cref{eq:compat2}, after multiplication by $\chi^k$, is the equation $\vartheta\gamma=\beta^k+\delta^k$.
Thus both conditions are necessary.
Conversely, let both conditions hold.
By \cref{prop:ns}, \cref{eq:reduced} holds.
Its first equation gives $\vartheta\alpha=\vartheta\beta+\delta^k-\gamma^k=1+\delta^k$, and its second equation gives $\vartheta\delta=\vartheta\gamma+\alpha^k-\beta^k+\gamma^k-\delta^k=\alpha^k+\gamma^k$.
Hence all four equations in~\cref{eq:ns-full} hold.
Since~\cref{eq:swap} preserves the full system, the same conditions apply to the second tuple.

Now let $(z_0,z_1,z_2,z_3,z_4)\coloneqq(1,\beta^k,\gamma^k,\delta^k,\alpha^k)$, extended periodically to $\Z$.
The four equations in~\cref{eq:ns-full}, together with $\vartheta=z_4+z_1$, give
\begin{equation}\label{eq:cyclic}
z_{i-1}+z_{i+1}=\vartheta z_i^{1/k},\qquad\text{that is,}\qquad z_i=\Big(\frac{z_{i-1}+z_{i+1}}{z_{-1}+z_1}\Big)^k,\qquad i\in\Z .
\end{equation}
All entries are strictly positive, and $z_1\ne z_4$ because $\alpha\ne\beta$.
\end{proof}

For $k\ge2$ we define the set of compatible parameters
\[
\mathcal A_k\coloneqq\big\{(u,v)\in(0,\infty)^2\colon\text{\cref{eq:compat1,eq:compat2} hold}\big\},
\]
and, to count its elements,
\[
\mathcal W_k\coloneqq\big\{w=(w_i)_{i\in\Z_5}\in(0,\infty)^5\colon w_i=w_{i-1}^k+w_{i+1}^k\text{ for every }i\in\Z_5\big\}.
\]
Throughout, indices are taken modulo $5$.
The dihedral group $\Dih$ of order $10$ acts on $\mathcal W_k$ by the rotations and reflections
\[
(\mathsf R_jw)_i\coloneqq w_{i+j},\qquad(\mathsf S_jw)_i\coloneqq w_{j-i},\qquad i,j\in\Z_5 .
\]

\begin{remark}\label{rem:dihedral}
The group $\Dih$ appears because of the five-periodic index set.
The equations defining $\mathcal W_k$ are encoded by the adjacency relation of the cycle $C_5$, so every symmetry of $C_5$ preserves the system.
With $\mathsf R\coloneqq\mathsf R_1$ and $\mathsf S\coloneqq\mathsf S_0$ we have $(\mathsf Rw)_i=w_{i+1}$, $(\mathsf Sw)_i=w_{-i}$, $\mathsf R^5=\mathsf S^2=1$ and $\mathsf S\mathsf R\mathsf S=\mathsf R^{-1}$.
They generate $\Dih$, whose ten elements are the five rotations $\mathsf R_j$ and the five reflections $\mathsf S_j=\mathsf S_0\mathsf R_j$, $j\in\Z_5$.
\end{remark}

Let
\[
\mathcal B_k\coloneqq\{w\in\mathcal W_k\colon \mathsf S_jw\ne w\text{ for every }j\in\Z_5\}/\Dih,\qquad N_k\coloneqq\#\mathcal B_k .
\]
The elements of $\mathcal B_k$ are the dihedral classes of strictly positive solutions without a reflection axis, that is, for every $j\in\Z_5$ there is $i$ with $w_i\ne w_{j-i}$.
This notation does not assert that such a class exists, and $\mathcal B_k$ may be empty.
Its finiteness follows from the next proposition.

\begin{proposition}\label{prop:cardinality}
For every integer $k\ge2$ the set $\mathcal A_k$ is finite, and
\[
\#\mathcal A_k=\begin{cases}5N_k,&k\in\{2,3\},\\4+5N_k,&k\ge4.\end{cases}
\]
In particular, for $k\ge4$,
\[
4\le\#\mathcal A_k\le\frac{k^4+k^3+k^2+k-2}{2}.
\]
\end{proposition}

\begin{proof}
\emph{Reduction to $\mathcal W_k$.}
We first count all positive normalised $5$-periodic boundary laws.
Let $x_i\coloneqq z_i^{1/k}$, $i\in\Z_5$.
The boundary-law equations~\cref{eq:cyclic} read $x_{i-1}^k+x_{i+1}^k=\vartheta x_i$ with $x_0=1$ and $\vartheta=x_4^k+x_1^k>0$.
After the rescaling $w_i\coloneqq\vartheta^{-1/(k-1)}x_i$ they become
\begin{equation}\label{eq:Wk}
w_i=w_{i-1}^k+w_{i+1}^k,\qquad i\in\Z_5 .
\end{equation}
Let $y_i\coloneqq w_i^k$, so that $w_j=y_{j-1}+y_{j+1}$.
Then
\[
w_i+w_{i-1}+w_{i+1}-w_{i-2}-w_{i+2}=(y_{i-1}+y_{i+1})+(y_{i-2}+y_i)+(y_i+y_{i+2})-(y_{i-3}+y_{i-1})-(y_{i+1}+y_{i+3}),
\]
and since $y_{i-3}=y_{i+2}$ and $y_{i+3}=y_{i-2}$, all terms except $2y_i$ cancel.
Hence~\cref{eq:Wk} implies
\begin{equation}\label{eq:Wk-lin}
w_i^k=\mathcal L_i(w)\coloneqq\tfrac12\big(w_i+w_{i-1}+w_{i+1}-w_{i-2}-w_{i+2}\big),\qquad i\in\Z_5 .
\end{equation}
Conversely, $\mathcal L_{i-1}(w)+\mathcal L_{i+1}(w)=w_i$ by a direct calculation with indices modulo five, so~\cref{eq:Wk-lin} implies~\cref{eq:Wk}.

\emph{Finiteness.}
Let $J\coloneqq\langle w_i^k-\mathcal L_i(w)\colon i\in\Z_5\rangle\subseteq\mathbb C[w_0,\dots,w_4]$.
In the quotient algebra $\mathbb C[w_0,\dots,w_4]/J$, every occurrence of $w_i^k$ may be replaced by the linear polynomial $\mathcal L_i(w)$.
Repeated replacement reduces the total degree, so the quotient is spanned by the $k^5$ monomials $w_0^{e_0}\cdots w_4^{e_4}$ with $0\le e_i<k$.
Consequently the system has at most $k^5$ distinct complex solutions, and $\mathcal W_k$ is finite.
The zero vector is a solution.
If $w$ is a solution and $\theta^{k-1}=1$, then $\widetilde w\coloneqq\theta w$ satisfies $\widetilde w_{i-1}^k+\widetilde w_{i+1}^k=\theta^kw_i=\theta w_i=\widetilde w_i$, so $\widetilde w$ is again a solution.
Each such scalar orbit of a non-zero solution contains $k-1$ distinct solutions and at most one strictly positive one.
Hence $(k-1)\#\mathcal W_k+1\le k^5$, that is, $\#\mathcal W_k\le1+k+k^2+k^3+k^4$.

\emph{The bijection with $\mathcal A_k$.}
The reflection $\mathsf S_0$ interchanges the solutions with $w_4>w_1$ and those with $w_4<w_1$.
The correspondence between normalised boundary laws and $\mathcal W_k$ sends $w$ to $z_i=(w_i/w_0)^k$.
For $w_4>w_1$, \cref{prop:ns} identifies the parameters uniquely by
\begin{equation}\label{eq:buv}
u=\frac{w_1}{w_4-w_1},\qquad v=\frac{w_2}{w_3-w_2}.
\end{equation}
Indeed, \cref{eq:ns-law} gives $z_1^{1/k}=\chi u$, $z_4^{1/k}=\chi(u+1)$, $z_2^{1/k}=\chi rv$ and $z_3^{1/k}=\chi r(v+1)$, hence $u=z_1^{1/k}/(z_4^{1/k}-z_1^{1/k})$ and $v=z_2^{1/k}/(z_3^{1/k}-z_2^{1/k})$, and substituting $z_i^{1/k}=w_i/w_0$ gives~\cref{eq:buv}.
The first denominator in~\cref{eq:buv} is positive since $w_4>w_1$, and $w_4-w_1=w_3^k-w_2^k>0$ implies $w_3>w_2$, so the second one is positive as well.
The compatibility equations of the boundary law are~\cref{eq:compat1,eq:compat2}, so the resulting pair lies in $\mathcal A_k$.
Conversely, by \cref{prop:ns,prop:ns-boundary-laws}, each pair in $\mathcal A_k$ gives a unique compatible normalised boundary law and hence a unique $w\in\mathcal W_k$ with $w_4>w_1$.
The two assignments are inverse to each other.

\emph{Counting.}
We have $w_4=w_1$ if and only if $w_3=w_2$, so the solutions fixed by $\mathsf S_0$ correspond to the symmetric class~\cref{eq:symclass}.
By \cref{prop:symmetric}, the number of positive solutions fixed by $\mathsf S_0$ is $Y_k=1$ for $k\in\{2,3\}$ and $Y_k=3$ for $k\ge4$, including the constant solution $w_i=2^{-1/(k-1)}$.
All remaining solutions occur in reflection pairs with exactly one member satisfying $w_4>w_1$.
Therefore $\#\mathcal A_k=(\#\mathcal W_k-Y_k)/2$, which proves finiteness and the upper bound.

\emph{Dihedral orbits.}
Since $5$ is prime, a non-constant solution has no non-trivial rotational symmetry.
It cannot be fixed by two distinct reflections, because their product is a non-trivial rotation.
By the orbit--stabiliser theorem, a non-constant solution with a reflection axis has an orbit of size five, and a solution without reflection axis has an orbit of size ten.
Each orbit of size five contains exactly one solution fixed by $\mathsf S_0$.
Indeed, let $w$ be fixed by the unique reflection $\mathsf S_j$.
For $t\in\Z_5$ we have $(\mathsf R_{-t}\mathsf S_0R_tw)_i=(\mathsf S_0R_tw)_{i-t}=(R_tw)_{t-i}=w_{2t-i}=(\mathsf S_{2t}w)_i$, so $\mathsf R_{-t}\mathsf S_0\mathsf R_t=\mathsf S_{2t}$.
Hence $R_tw$ is fixed by $\mathsf S_0$ if and only if $\mathsf S_{2t}w=w$.
Since $w$ has exactly one reflection axis and multiplication by $2$ is a bijection of $\Z_5$, there is exactly one such $t$.
Thus the number of non-constant orbits of size five is $Y_k-1$, and by definition of $N_k$ the remaining non-constant orbits are the $N_k$ orbits of size ten.
It follows that $\#\mathcal W_k=1+5(Y_k-1)+10N_k$, that is, $\#\mathcal W_k=1+10N_k$ for $k\in\{2,3\}$ and $\#\mathcal W_k=11+10N_k$ for $k\ge4$.
Together with $\#\mathcal A_k=(\#\mathcal W_k-Y_k)/2$ this proves the cardinality formula and the lower bound for $k\ge4$.
\end{proof}

\begin{remark}\label{rem:numerics}
For $k\ge4$, the lower bound $\#\mathcal A_k\ge4$ guarantees solutions of~\cref{eq:five} with $\alpha\ne\beta$, and hence outside the symmetric class~\cref{eq:symclass}.
This does not imply the existence of boundary laws without reflection symmetry.
The four parameter pairs arise from cyclic height shifts of the two non-constant symmetric laws.
These shifts need not satisfy~\cref{eq:symclass} in the chosen coordinates, but they are reflection-symmetric with respect to another axis.
Consequently they do not produce reflection-asymmetric laws or additional GGMs.

For $k\ge4$, laws without a reflection axis exist if and only if $N_k>0$. 
We do not know any integer $k\ge2$ for which this occurs.
Equivalently, it is open whether~\cref{eq:Wk} has a strictly positive solution without reflection symmetry.
Numerical searches for $k\in\{2,\dots,15\}\cup\{20,50,100\}$ found only reflection-symmetric positive solutions.
For $k\in\{2,3\}$ the only positive solution found is the constant one, in accordance with \cref{prop:symmetric}.
For every tested $k\ge4$, the eleven positive solutions found form three $\Dih$-orbits: the constant orbit 
and two non-constant reflection-symmetric orbits of size five.
These computations are consistent with $N_k=0$, but they do not prove it.
\end{remark}
\subsection{Period eight on the binary tree}\label{sec:period-eight}
For $q\ge6$ no general analysis is available.
For $k=2$ and $q=8$, however, there is an explicit one-parameter family of positive solutions.

\begin{proposition}\label{prop:q8}
Let $k=2$, let $a\coloneqq2^{-3/2}$ and $b\coloneqq(a-2a^2)^{1/2}$, and for $\varphi\in\R$ let
\[
w^\varphi_i\coloneqq a+b\cos\Big(\frac{\pi i}{4}+\varphi\Big),\qquad z^\varphi_i\coloneqq\Big(\frac{w^\varphi_i}{w^\varphi_0}\Big)^2,\qquad i\in\Z .
\]
\begin{enumerate}
\item The sequence $z^\varphi$ is a positive solution of~\cref{eq:homog} with $z^\varphi_0=1$ and least height period $8$.
\item For $\varphi,\psi\in\R$ there are $t>0$ and $s\in\Z$ with $z^\psi_i=tz^\varphi_{i+s}$ for all $i\in\Z$ if and only if $\psi-\varphi\in(\pi/4)\Z$.
\item There is $c\in\Z$ with $z^\varphi_{c-i}=z^\varphi_i$ for all $i\in\Z$ if and only if $\varphi\in(\pi/8)\Z$.
\end{enumerate}
\end{proposition}

\begin{proof}
Write $\theta_i\coloneqq\pi i/4+\varphi$ and $w_i\coloneqq w^\varphi_i$.
Since $a=2^{-3/2}>1/3$, we have $0<a-2a^2<a^2$, so $0<b<a$ and $w_i\ge a-b>0$.

(1) We have $\cos(\theta-\pi/4)+\cos(\theta+\pi/4)=\sqrt2\cos\theta$ and $\cos^2(\theta-\pi/4)+\cos^2(\theta+\pi/4)=1+\cos(2\theta)\cos(\pi/2)=1$.
Hence
\[
w_{i-1}^2+w_{i+1}^2=2a^2+b^2+2\sqrt2\,ab\cos\theta_i=a+b\cos\theta_i=w_i,
\]
since $2\sqrt2\,a=1$ and $2a^2+b^2=a$.
It follows that $z_{-1}+z_1=w_0/w_0^2=1/w_0$ and $z_{i-1}+z_{i+1}=w_i/w_0^2=(z_{-1}+z_1)\,z_i^{1/2}$, which is~\cref{eq:homog} for $k=2$; moreover $z_0=1$ and $z_i>0$.
Clearly $w_{i+8}=w_i$.
Since $w_{i+4}-a=-(w_i-a)$ and $w_0-a$ and $w_2-a=-b\sin\varphi$ do not both vanish, $4$ is not a period of $w$, so the least period of $w$, and hence of $z$, is $8$.

(2) If $\psi=\varphi+\pi s/4$ with $s\in\Z$, then $w^\psi_i=w^\varphi_{i+s}$, hence $z^\psi_i=z^\varphi_{i+s}/z^\varphi_s$.
Conversely, let $z^\psi_i=tz^\varphi_{i+s}$ for all $i$.
Taking square roots gives $w^\psi_i=Cw^\varphi_{i+s}$ for some $C>0$.
Both $w^\psi$ and $(w^\varphi_{i+s})_i$ satisfy $w_i=w_{i-1}^2+w_{i+1}^2$ by the proof of~(1), so $Cw^\varphi_{i+s}=C^2w^\varphi_{i+s}$ and $C=1$.
Evaluating at $i=0$ and $i=2$ gives $\cos\psi=\cos(\varphi+\pi s/4)$ and $\sin\psi=\sin(\varphi+\pi s/4)$, so $\psi-\varphi\in\pi s/4+2\pi\Z\subseteq(\pi/4)\Z$.

(3) Since $w_i>0$, the condition $z_{c-i}=z_i$ is equivalent to $w_{c-i}=w_i$, that is, to
\[
\cos(\theta_{c-i})-\cos(\theta_i)=-2\sin\Big(\frac{\pi c}{8}+\varphi\Big)\sin\Big(\frac{\pi(c-2i)}{8}\Big)=0\qquad\text{for all }i\in\Z .
\]
Choosing $i$ with $c-2i\in\{1,2\}$ shows that this holds if and only if $\pi c/8+\varphi\in\pi\Z$.
Such $c\in\Z$ exists if and only if $\varphi\in(\pi/8)\Z$.
\end{proof}

\begin{remark}\label{rem:q8}
By \cref{prop:q8}(2), the laws $z^\varphi$, $\varphi\in[0,\pi/4)$, are pairwise inequivalent under positive factors and cyclic height shifts.
Since $\varphi\mapsto w^\varphi$ is a curve of solutions of the cyclic system $w_i=w_{i-1}^2+w_{i+1}^2$, $i\in\Z_8$, its Jacobian is singular along the curve.
By \cref{prop:q8}(3), for $\varphi\notin(\pi/8)\Z$ the law $z^\varphi$ has no reflection axis, in contrast to the numerical findings for $q=5$ in \cref{rem:numerics}.
The construction uses $\cos(\pi/2)=0$: squaring produces a second harmonic, whose contributions cancel for the shift $\pi/4$.
In~\cite[Theorem~3]{HK21coex} a sufficient condition for the existence of $q$-periodic boundary laws is given for a general class of models; that theorem assumes strictly positive transfer weights and does not apply to the hard-constraint weights of the present model.
\end{remark}

\begin{remark}\label{rem:higher-q}
The explicit construction of \cref{prop:q8} does not extend to other periods.
For $k=2$ and $w_i=a+b\cos(\alpha i+\varphi)$, the equation $w_i=w_{i-1}^2+w_{i+1}^2$ closes only if $\cos(2\alpha)=0$, and the first Fourier mode then requires $4a\cos\alpha=1$; positivity forces $\alpha=\pi/4$, that is, period $8$.
For $k\ge3$ a single harmonic would require $\cos(2\alpha)=\cos(3\alpha)=0$.

Numerical searches for $k=2$, by Newton's method from many random starting points, give the following picture, which we do not prove.
For $q=6$ only the constant solution was found.
For each $q\in\{7,9,10,11,12,16\}$, exactly two non-constant positive solutions of least period $q$ were found up to cyclic shifts and reflections.
Both are reflection-symmetric and non-degenerate, that is, the Jacobian of the cyclic system is invertible, in analogy with $z^\pm$ for $q=5$ and $k\ge4$.
Their minima become very small as $q$ grows; for $q=16$ they are about $2.6\cdot10^{-29}$ and $3.8\cdot10^{-21}$.
For $q=8$, in contrast, only the one-parameter family of \cref{prop:q8} was found.
It connects the two reflection-symmetric types, at $\varphi\in(\pi/8)\Z$, through laws without reflection axis.

Note that the recursion $z_{i+1}+z_{i-1}=\vartheta z_i^{1/k}$ defines an area-preserving, reversible map $(z_{i-1},z_i)\mapsto(z_i,z_{i+1})$, compare the symplectic viewpoint of~\cite{AbMa26}, and $q$-periodic laws are periodic orbits around its fixed point $z\equiv1$.
This invites the use of qualitative dynamical-systems methods to understand bifurcations of orbits; see, for example,~\cite{GH83,Kuz04} for bifurcation theory, \cite{Gol01,KH95,Mei92} for area-preserving twist maps and their periodic orbits, and~\cite{RQ92} for reversible maps.
A proof is left open, and we make no existence claim for $q\ge6$ beyond \cref{prop:q8}.
\end{remark}
\section{Gradient Gibbs measures from height-periodic boundary laws}\label{sec:ggm}

In this section we adapt the construction of~\cite[Section~3]{HK21coex} to our model.
A GGM describes height differences, irrespective of whether the underlying height model is localised or delocalised.
We call a GGM \emph{$q$-height-periodic} if it is generated by a spatially homogeneous positive $q$-periodic boundary law.
Recall the transfer weights $Q(n)=\1\{n=\pm1\}$ from~\cref{eq:transfer}.

\subsection{Construction}\label{sec:construction}
Let $z=(z_0,\dots,z_{q-1})$ be a positive $q$-periodic boundary law, extended periodically to $\Z$.
The corresponding transition kernel on $\Z$ is
\[
P_z(i,j)\coloneqq\frac{Q(i-j)\,z_j}{\sum_{l\in\Z}Q(i-l)\,z_l}.
\]
Since this kernel is periodic modulo $q$, it can be folded onto $\Z_q=\{0,1,\dots,q-1\}$.
Let $Q_q(\bar s)\coloneqq\sum_{n\equiv s\bmod q}Q(n)$.
For $q\ge3$, $Q_q$ is supported on the two distinct classes $\bar1$ and $\overline{-1}$, with weight one on each.
For $q\in\{1,2\}$, both increments $\pm1$ belong to the same residue class, whose folded weight is therefore two.
The transition matrix of the resulting \emph{fuzzy chain} is
\begin{equation}\label{eq:fuzzy}
K_q(\bar i,\bar j)\coloneqq\frac{Q_q(\bar i-\bar j)\,z_{\bar j}}{\sum_{\bar s\in\Z_q}Q_q(\bar i-\bar s)\,z_{\bar s}}.
\end{equation}
For $q=5$,
\begin{equation}\label{eq:K5}
K_5=\begin{pmatrix}
0&\dfrac{z_1}{z_1+z_4}&0&0&\dfrac{z_4}{z_1+z_4}\\[2mm]
\dfrac{z_0}{z_0+z_2}&0&\dfrac{z_2}{z_0+z_2}&0&0\\[2mm]
0&\dfrac{z_1}{z_1+z_3}&0&\dfrac{z_3}{z_1+z_3}&0\\[2mm]
0&0&\dfrac{z_2}{z_2+z_4}&0&\dfrac{z_4}{z_2+z_4}\\[2mm]
\dfrac{z_0}{z_0+z_3}&0&0&\dfrac{z_3}{z_0+z_3}&0
\end{pmatrix}.
\end{equation}
For a symmetric law~\cref{eq:symform}, indexed as $(z_0,z_1,z_2,z_3,z_4)=(1,a,c,c,a)$, we obtain
\[
K_5=\begin{pmatrix}
0&\dfrac12&0&0&\dfrac12\\[2mm]
\dfrac1{1+c}&0&\dfrac c{1+c}&0&0\\[2mm]
0&\dfrac a{a+c}&0&\dfrac c{a+c}&0\\[2mm]
0&0&\dfrac c{a+c}&0&\dfrac a{a+c}\\[2mm]
\dfrac1{1+c}&0&0&\dfrac c{1+c}&0
\end{pmatrix}.
\]

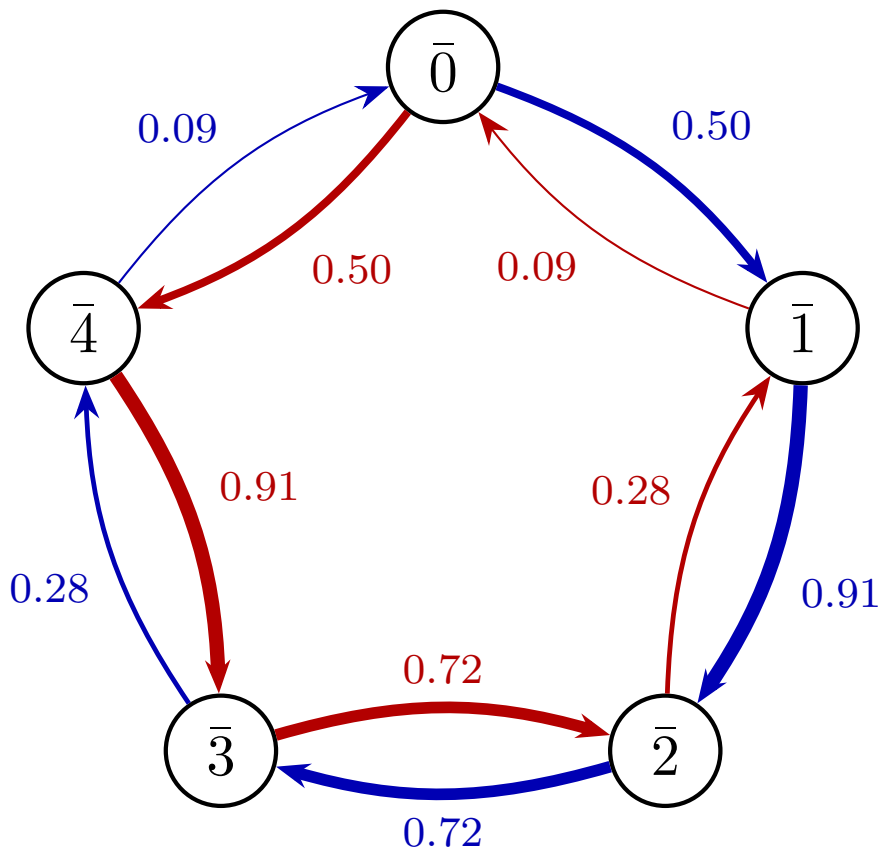
\begin{figure}[ht]
\centering
\begin{tikzpicture}[scale=1.25,>={Stealth[length=2.2mm]}]
\def\R{2.0}
\foreach \i in {0,...,4}{
  \node[circle,draw,thick,minimum size=7mm,fill=white] (n\i) at ({90-72*\i}:\R) {$\bar\i$};
}
\draw[->,line width=1.5pt,blue!70!black] (n0) to[bend left=16] node[auto,font=\scriptsize]{$0.50$} (n1);
\draw[->,line width=2.7pt,blue!70!black] (n1) to[bend left=16] node[auto,font=\scriptsize]{$0.91$} (n2);
\draw[->,line width=2.2pt,blue!70!black] (n2) to[bend left=16] node[auto,font=\scriptsize]{$0.72$} (n3);
\draw[->,line width=0.9pt,blue!70!black] (n3) to[bend left=16] node[auto,font=\scriptsize]{$0.28$} (n4);
\draw[->,line width=0.4pt,blue!70!black] (n4) to[bend left=16] node[auto,font=\scriptsize]{$0.09$} (n0);
\draw[->,line width=1.5pt,red!70!black] (n0) to[bend left=16] node[auto,font=\scriptsize]{$0.50$} (n4);
\draw[->,line width=2.7pt,red!70!black] (n4) to[bend left=16] node[auto,font=\scriptsize]{$0.91$} (n3);
\draw[->,line width=2.2pt,red!70!black] (n3) to[bend left=16] node[auto,font=\scriptsize]{$0.72$} (n2);
\draw[->,line width=0.9pt,red!70!black] (n2) to[bend left=16] node[auto,font=\scriptsize]{$0.28$} (n1);
\draw[->,line width=0.4pt,red!70!black] (n1) to[bend left=16] node[auto,font=\scriptsize]{$0.09$} (n0);
\end{tikzpicture}
\caption{The fuzzy chain $K_5$ of the law $z^+$ from \cref{thm:symmetric-ggm} for $k=4$ on $\Z_5$ (arrow widths proportional to the approximated transition probabilities). ($z^+$ is shown in \cref{fig:laws}.) Since the lifting is deterministic for $q=5$, a step $\bar\imath\to\overline{\imath+1}$ (blue) is a gradient $+1$ and a step $\bar\imath\to\overline{\imath-1}$ (red) a gradient $-1$. The hidden residue is pushed towards $\bar2,\bar3$, where $z^+$ is large, which slows the spread of the heights along a ray compared with the free measure. By the symmetry $z_{-i}=z_i$, $K_5(\bar\imath,\overline{\imath+1})=K_5(\overline{-\imath},\overline{-\imath-1})$.}\label{fig:fuzzy}
\end{figure}

For $k=4$ the fuzzy chain of the law $z^+$ from \cref{thm:symmetric-ggm} is shown in \Cref{fig:fuzzy}.

The integer-valued gradient is recovered conditionally on the fuzzy increment.
For $\bar s\in\Z_q$ with $Q_q(\bar s)>0$ let
\begin{equation*}
\rho_q(n\lvert\bar s)\coloneqq\frac{\1\{n\equiv s\bmod q\}\,Q(n)}{Q_q(\bar s)},\qquad n\in\Z .
\end{equation*}
Classes with zero folded weight are never reached, and the kernel may be defined arbitrarily there.
For $q=5$ the lifting is deterministic, $\rho_5(n\lvert\bar1)=\1\{n=1\}$ and $\rho_5(n\lvert\bar4)=\1\{n=-1\}$.
For $q\in\{1,2\}$, the unique reachable class assigns probability $1/2$ to each of the increments $\pm1$.

Let
\[
n_i\coloneqq\sum_{s\in\Z_q}Q_q(i-s)\,z_s=z_{i-1}+z_{i+1},\qquad Z_z\coloneqq\sum_{i\in\Z_q}z_in_i,\qquad p\coloneqq\frac{k+1}{k},
\]
where the equality defining $n_i$ includes the folded multiplicities for $q\in\{1,2\}$.
The normalised boundary-law equation gives $n_i=n_0z_i^{1/k}$.
The fuzzy chain has the stationary distribution
\begin{equation}\label{eq:stationary}
\pi_i\coloneqq\frac{z_in_i}{Z_z}=\frac{z_i^p}{\sum_{j\in\Z_q}z_j^p}.
\end{equation}
Indeed, $Q_q(i-j)=Q_q(j-i)$, hence $\pi_iK_q(i,j)=z_iQ_q(i-j)z_j/Z_z=\pi_jK_q(j,i)$, so $\pi$ satisfies detailed balance and is stationary.

The stationary reversible kernel $K_q$ defines a tree-indexed Markov chain $(\sigma'_x)_{x\in V}$ on $\Z_q^V$.
Fix a vertex $o$ and let $\P^z_{o,\bar s}$ denote its law conditional on $\sigma'_o=\bar s$, i.e.,
for every $\sigma'_T\in\Z_q^T$,
\[
\P^z_{o,\bar s}(\sigma'_T)
=
\1\{\sigma'_o=\bar s\}
\prod_{(x,y)\in E_o(T)}
K_q(\sigma'_x,\sigma'_y) =
\1\{\sigma'_o=\bar s\}
\prod_{(x,y)\in E_o(T)}
\frac{Q_q(\sigma'_x-\sigma'_y)z_{\sigma'_y}}
{\sum_{\bar r\in\Z_q}Q_q(\sigma'_x-\bar r)z_{\bar r}},
\]
where $x$ is closer to $o$ than $y$.
Then $\P^z\coloneqq\sum_{\bar s\in\Z_q}\pi_{\bar s}\P^z_{o,\bar s}$ does not depend on the choice of $o$ and is invariant under tree automorphisms.
Let $T$ be a finite connected vertex set containing $o$, and let $E(T)$ contain one orientation of every edge of the subtree induced by $T$.
The gradient measure $\nu^z$ is defined by the finite-volume marginals
\begin{equation}\label{eq:nuz}
\nu^z\big(\eta_{E(T)}=\zeta_{E(T)}\big)\coloneqq\sum_{\sigma'_T\in\Z_q^T}\P^z(\sigma'_T)\prod_{(x,y)\in E(T)}\rho_q\big(\zeta_{(x,y)}\lvert\sigma'_y-\sigma'_x\big).
\end{equation}

\begin{proposition}\label{prop:construction}
Let $q\in\N$ and let $z$ be a positive $q$-periodic solution of~\cref{eq:homog}.
Then~\cref{eq:nuz} consistently defines a probability measure $\nu^z$ on $(\Omega,\Fgrad)$.
It is supported on $\{-1,1\}^{\Lvec}$, invariant under all tree automorphisms, and a gradient Gibbs measure.
\end{proposition}

\begin{proof}
\emph{Consistency and invariance.}
Let $\nu_T^z$ denote the right-hand side of~\cref{eq:nuz}.  If
$T\subseteq T'$ are finite connected subtrees, orient their edges
compatibly and set $F=E(T')\setminus E(T)$.  The marginals of $\P^z$
are consistent, since summing over a leaf state uses
$\sum_jK_q(i,j)=1$.  Moreover, for $\zeta\in\Z^{E(T)}$, we have
\[
\sum_{\zeta'\in\Z^F}\nu_{T'}^z(\zeta,\zeta')=\sum_{\sigma'_{T'}}\P^z(\sigma'_{T'})
  \prod_{(x,y)\in E(T)}
  \rho_q(\zeta_{(x,y)}\lvert\sigma'_y-\sigma'_x)
  \prod_{(x,y)\in F}\sum_{n\in\Z}
  \rho_q(n\lvert\sigma'_y-\sigma'_x)=\nu_T^z(\zeta),
\]
because each $\rho_q(\,\cdot\lvert\bar s)$ is a probability distribution.
Thus the marginals are consistent, and Kolmogorov's extension theorem
defines $\nu^z$.
Reversing the orientation of an edge replaces $\zeta_b$ and $\sigma'_y-\sigma'_x$ by their negatives, and $\rho_q(-n\lvert-\bar s)=\rho_q(n\lvert\bar s)$ since $Q$ is even; so~\cref{eq:nuz} does not depend on the chosen orientations.
Since $\P^z$ is invariant under tree automorphisms and $\rho_q$ depends only on residue differences, $\nu^z$ is invariant as well.
Since $Q(n)=0$ for $n\ne\pm1$, $\nu^z$ is supported on $\{-1,1\}^{\Lvec}$, in particular $\nu^z(\Hom(\Gamma^k,\Z))=1$.

\emph{A cylinder formula.}
Let $T$ be finite and connected, let $o\in T$, orient the edges in $E(T)$ away from $o$, and let $d_T(x)$ be the degree of $x$ in the subtree induced by $T$.
By~\cref{eq:fuzzy,eq:stationary},
\[
\P^z(\sigma'_T)=\frac{z_{\sigma'_o}n_{\sigma'_o}}{Z_z}\prod_{(x,y)\in E(T)}\frac{Q_q(\sigma'_y-\sigma'_x)\,z_{\sigma'_y}}{n_{\sigma'_x}}=\frac1{Z_z}\prod_{x\in T}z_{\sigma'_x}n_{\sigma'_x}^{1-d_T(x)}\prod_{(x,y)\in E(T)}Q_q(\sigma'_y-\sigma'_x),
\]
since every vertex $x\ne o$ has exactly one parent and $d_T(x)-1$ children in $T$, whereas $o$ has $d_T(o)$ children.
By $n_i=n_0z_i^{1/k}$, the factor at $x$ equals $n_0^{1-d_T(x)}z_{\sigma'_x}^{(k+1-d_T(x))/k}$.
Moreover $\rho_q(n\lvert\bar s)\,Q_q(\bar s)=\1\{n\equiv s\bmod q\}\,Q(n)$.
For a configuration $\zeta$ on $E(T)$ let $h_o(x)\coloneqq\sum_{b\in[o,x]}\zeta_b$, where $[o,x]$ is the simple path from $o$ to $x$ with every edge oriented in the direction of travel.
The congruences $\zeta_{(x,y)}\equiv\sigma'_y-\sigma'_x\bmod q$ along the tree force $\sigma'_x\equiv\sigma'_o+h_o(x)$, so summing~\cref{eq:nuz} over $\sigma'_T$ gives
\begin{equation}\label{eq:cylinder-general}
\nu^z\big(\eta_{E(T)}=\zeta_{E(T)}\big)=C_T\sum_{s\in\Z_q}\prod_{x\in T}z_{s+h_o(x)}^{(k+1-d_T(x))/k}\prod_{b\in E(T)}Q(\zeta_b),\qquad C_T\coloneqq\frac{n_0^{\sum_{x\in T}(1-d_T(x))}}{Z_z},
\end{equation}
where the indices of $z$ are taken modulo $q$.
Let $\Lambda$ be finite and connected and $T=\Lambda\cup\partial\Lambda$.
Then $d_T(x)=k+1$ for $x\in\Lambda$, and $d_T(y)=1$ for $y\in\partial\Lambda$, since in a tree a vertex outside the connected set $\Lambda$ has at most one neighbour in $\Lambda$, and two vertices of $\partial\Lambda$ are not adjacent.
Thus~\cref{eq:cylinder-general} becomes
\begin{equation*}
\nu^z\big(\eta_{E(T)}=\zeta_{E(T)}\big)=C_T\Big(\sum_{s\in\Z_q}\prod_{y\in\partial\Lambda}z_{s+h_o(y)}\Big)\prod_{b\cap\Lambda\ne\emptyset}Q(\zeta_b).
\end{equation*}

\emph{The DLR equation.}
Let $\Lambda$ be finite and connected, let $\Delta\supseteq\Lambda$ be finite and connected, and let $T\coloneqq\Delta\cup\partial\Delta$.
Let $E_\Lambda\subseteq E(T)$ be the set of edges with an endpoint in $\Lambda$.
We partition the configurations on $E(T)$ according to their values on $E(T)\setminus E_\Lambda$ and the induced relative heights on $\partial\Lambda$.
If $\zeta$ and $\zeta'$ lie in the same cell, they induce the same relative heights $h(y)-h(x)$ for all $x,y\in T\setminus\Lambda$, because the path between two such vertices consists of exterior edges and, possibly, a segment between two vertices of $\partial\Lambda$.
Apply~\cref{eq:cylinder-general} with $o\in\partial\Lambda$.
The vertices of $\Lambda$ have degree $k+1$ in $T$ and contribute the exponent zero, so the $s$-sum depends only on $h_o$ on $T\setminus\Lambda$ and coincides for $\zeta$ and $\zeta'$, and so do the factors $Q(\zeta_b)$ with $b\notin E_\Lambda$.
Hence
\[
\frac{\nu^z(\eta_{E(T)}=\zeta)}{\nu^z(\eta_{E(T)}=\zeta')}=\prod_{b\in E_\Lambda}\frac{Q(\zeta_b)}{Q(\zeta'_b)}.
\]
Thus, conditionally on a cell, the configuration on $E_\Lambda$ has a law proportional to $\prod_{b\in E_\Lambda}Q(\zeta_b)$ on the configurations compatible with the cell.
This is the gradient image of $\kappa_\Lambda$: since $\kappa_\Lambda$ commutes with common height shifts, it maps bounded $\Fgrad$-measurable functions to $\mathcal T^\nabla_\Lambda$-measurable ones, and given the exterior gradients and the relative heights on $\partial\Lambda$ it weights the compatible interior gradients by $\prod_{b\in E_\Lambda}Q(\zeta_b)$.
Let $f$ be bounded and depend only on the gradients in $E(T)$ for some such $\Delta$.
Then $\kappa_\Lambda f$ is constant on every cell $A$, and the preceding identity gives $\nu^z(\1_A\kappa_\Lambda f)=\nu^z(\1_Af)$.
Summing over the cells yields $\nu^z\kappa_\Lambda f=\nu^z f$.
A monotone class argument extends this to all bounded $\Fgrad$-measurable $f$, so $\nu^z\kappa_\Lambda=\nu^z$ on $\Fgrad$.
Finally, every finite $\Lambda$ is contained in a finite connected $\Lambda'$, and $\kappa_{\Lambda'}\kappa_\Lambda=\kappa_{\Lambda'}$ gives $\nu^z\kappa_\Lambda=\nu^z\kappa_{\Lambda'}\kappa_\Lambda=\nu^z\kappa_{\Lambda'}=\nu^z$.
\end{proof}

\subsection{Identification}\label{sec:identification}
Two elementary transformations of a boundary law leave its gradient measure unchanged.
To make the dependence on the boundary law explicit, write $K_q^z$
and $\pi^z$ for the kernel in~\cref{eq:fuzzy} and its stationary
distribution in~\cref{eq:stationary}.  If $t>0$, then
$K_q^{tz}=K_q^z$ and $\pi^{tz}=\pi^z$, since the common factor $t$
cancels in their definitions.
If $(\mathsf R_sz)_i\coloneqq z_{i+s}$ for $s\in\Z_q$, then $K_q^{\mathsf R_sz}(i,j)=K_q^z(i+s,j+s)$ and $\pi^{\mathsf R_sz}_i=\pi^z_{i+s}$.
The latter transformation relabels every hidden residue by the same element of $\Z_q$ and therefore preserves all residue differences.
Since the lifting kernel depends only on these differences,
\begin{equation}\label{eq:bl-equivalence}
\nu^{tz}=\nu^z,\qquad\nu^{\mathsf R_sz}=\nu^z .
\end{equation}

A one-edge marginal cannot distinguish these measures.
For an oriented edge $b=(x,y)$ and $q=5$,~\cref{eq:K5,eq:stationary} give
\[
\nu^z(\eta_b=1)=\sum_{i\in\Z_5}\pi_iK_5(i,i+1)=\frac{1}{Z_z}\sum_{i\in\Z_5}z_iz_{i+1},\qquad\nu^z(\eta_b=-1)=\frac{1}{Z_z}\sum_{i\in\Z_5}z_iz_{i-1}.
\]
The two sums coincide by cyclic reindexing, and
\[
Z_z=\sum_{i\in\Z_5}z_i(z_{i-1}+z_{i+1})=2\sum_{i\in\Z_5}z_iz_{i+1}.
\]
Hence $\nu^z(\eta_b=1)=\nu^z(\eta_b=-1)=1/2$.
Distinct measures must therefore be identified through correlations or asymptotic observables.
The following lemma gives the identification condition.
\begin{lemma}\label{lem:ident}
Let $q\in\N$ and let $z$ and $\widetilde z$ be positive spatially homogeneous $q$-height-periodic boundary laws.
Then $\nu^z=\nu^{\widetilde z}$ if and only if there are $t>0$ and $s\in\Z_q$ with $\widetilde z_i=tz_{i+s}$ for all $i\in\Z_q$.
\end{lemma}
\begin{proof}
The idea is to read off the stationary distribution of the hidden chain, up to a cyclic shift, from the empirical residue frequencies along a ray.

Fix an infinite simple ray $(x_0,x_1,\dots)$, oriented in this order, and write $X_n\coloneqq\sigma'_{x_n}\in\Z_q$.
The hidden chain moves from $\bar\imath$ to $\overline{\imath\pm1}$ with strictly positive probabilities, so it is irreducible on $\Z_q$, and its stationary distribution is~\cref{eq:stationary}.
For an oriented edge $b$ let $\bar\eta_b\coloneqq\eta_b\bmod q\in\Z_q$ be the residue of the gradient.
Since $\rho_q(\cdot\lvert\bar s)$ is supported on $\{n\colon n\equiv s\bmod q\}$, we have $\bar\eta_{(x_m,x_{m+1})}=X_{m+1}-X_m$ in $\Z_q$ for every $m$.
Hence the displacement
\[
\tau_0\coloneqq0,\qquad\tau_n\coloneqq\sum_{m=0}^{n-1}\eta_{(x_m,x_{m+1})},\qquad n\ge1,
\]
satisfies $\tau_n\bmod q=(X_n-X_0)\bmod q$.
Define the gradient-measurable vector $F(\eta)=(F_j(\eta))_{j\in\Z_q}$ by
\[
F_j(\eta)\coloneqq\lim_{N\to\infty}\frac1N\sum_{n=0}^{N-1}\1\{\tau_n\bmod q=j\}
\]
whenever all $q$ limits exist, and arbitrarily otherwise.
By the ergodic theorem for finite irreducible Markov chains, applied to the hidden chain together with the gradients on the joint probability space of the construction, $F_j(\eta)=\pi_{j+X_0}$ almost surely.
Thus $F(\eta)$ lies almost surely in the cyclic orbit $\mathcal O(\pi)\coloneqq\{(\pi_{j+s})_{j\in\Z_q}\colon s\in\Z_q\}$.

If $\nu^z=\nu^{\widetilde z}$, the $\Fgrad$-measurable observable $F$ has the same law under both measures and therefore lies almost surely in both $\mathcal O(\pi)$ and $\mathcal O(\widetilde\pi)$.
These two finite orbits intersect and hence coincide, so $\widetilde\pi_i=\pi_{i+s}$ for some $s\in\Z_q$.
By~\cref{eq:stationary}, $\widetilde z_i=tz_{i+s}$ with $t=\big(\sum_j\widetilde z_j^p/\sum_jz_j^p\big)^{1/p}>0$.
Conversely, if this relation holds, then~\cref{eq:bl-equivalence} gives $\nu^{\widetilde z}=\nu^z$.
\end{proof}

\subsection{The resulting measures}\label{sec:resulting}

\begin{theorem}\label{thm:symmetric-ggm}
For the locally uniform random homomorphism model on the Cayley tree of order $k\ge4$, the positive $5$-height-periodic boundary laws with $\alpha=\beta$ generate exactly two distinct non-free GGMs, which are invariant under all tree automorphisms.
\end{theorem}

\begin{proof}
By \cref{prop:symmetric}, the symmetric boundary-law equations have exactly two non-constant normalised solutions, corresponding to $\alpha_-<1<\alpha_+$.
Let $a_\pm\coloneqq\alpha_\pm^k$ and $c_\pm\coloneqq2a_\pm^{(k+1)/k}-1>0$.
The corresponding boundary laws are $z^\pm=(1,a_\pm,c_\pm,c_\pm,a_\pm)$, and \cref{prop:construction} gives GGMs that are invariant under all tree automorphisms.

For a non-constant symmetric solution, either $0<c<a<1$ or $1<a<c$, since $f_k(x)-x=(1-x^{-k})/2$ has the sign of $x-1$.
Thus  $1$ occurs once, whereas $a$ and $c$ occur twice each.
If $z^-$ and $z^+$ were related by a positive rescaling and a cyclic shift, their unique singleton coordinates would have to correspond.
The normalisation $z^-_0=z^+_0=1$ would then force the scaling factor to be one and the shift to fix the residue zero, contradicting $a_-<1<a_+$.
By \cref{lem:ident}, the two GGMs are distinct, and both differ from the free GGM generated by the constant law.
These are all non-constant symmetric solutions, so exactly two non-free GGMs arise in this class.
Since $5$ is prime and the laws are not constant, their least height period is $5$.
\end{proof}

\begin{figure}[ht]
\centering
\begin{tikzpicture}
\begin{semilogyaxis}[width=0.7\textwidth,height=5.2cm,xmin=-5.5,xmax=9.5,ymin=0.08,ymax=16,
 xtick={-5,...,9},xlabel={height $i$},ylabel={$z_i$},
 legend style={at={(1.02,0.5)},anchor=west,font=\small,draw=none,fill=none},
 grid=none,axis lines=left]
\addplot[densely dashed,gray,domain=-5.5:9.5,samples=2]{1};
\addlegendentry{constant law}
\addplot[thick,blue!70!black,mark=*,mark size=1.6pt] coordinates {(-5,1.000000) (-4,3.915740) (-3,10.016591) (-2,10.016591) (-1,3.915740) (0,1.000000) (1,3.915740) (2,10.016591) (3,10.016591) (4,3.915740) (5,1.000000) (6,3.915740) (7,10.016591) (8,10.016591) (9,3.915740)};
\addlegendentry{$z^+$}
\addplot[thick,red!70!black,mark=square*,mark size=1.6pt] coordinates {(-5,1.000000) (-4,0.635635) (-3,0.135114) (-2,0.135114) (-1,0.635635) (0,1.000000) (1,0.635635) (2,0.135114) (3,0.135114) (4,0.635635) (5,1.000000) (6,0.635635) (7,0.135114) (8,0.135114) (9,0.635635)};
\addlegendentry{$z^-$}
\fill[gray,opacity=0.08] (axis cs:-0.5,0.08) rectangle (axis cs:4.5,16);
\end{semilogyaxis}
\end{tikzpicture}
\caption{The two non-constant symmetric $5$-periodic boundary laws for $k=4$, normalised by $z_0=1$ (logarithmic scale; one period shaded). One period reads $(1,a_\pm,c_\pm,c_\pm,a_\pm)$ with $0<c_-<a_-<1<a_+<c_+$. The value $1$ occurs once per period and is the maximum of $z^-$ but the minimum of $z^+$, so no positive factor and cyclic shift maps one law to the other; this is the argument behind \cref{thm:symmetric-ggm}. Exact values from the zeros of $E_4$: $a_-\approx0.6356$, $c_-\approx0.1351$, $a_+\approx3.9157$, $c_+\approx10.0166$.}\label{fig:laws}
\end{figure}
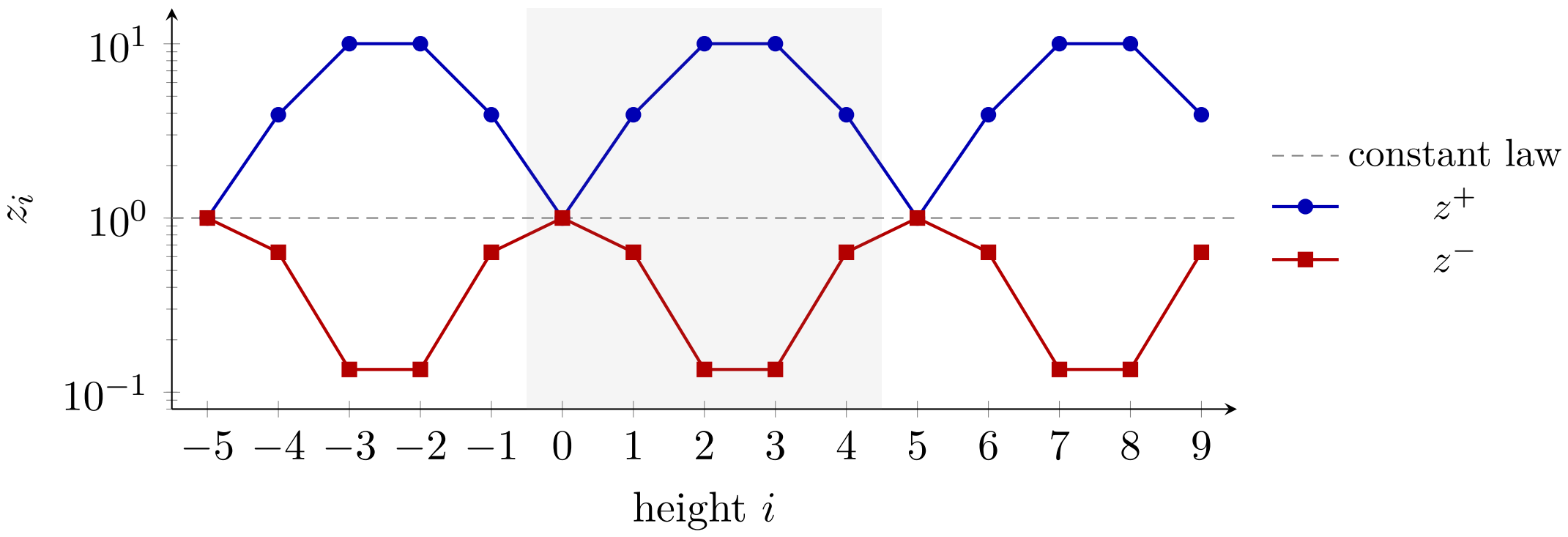

\Cref{fig:laws} shows the two laws $z^\pm$ for $k=4$.

\subsubsection*{The non-symmetric case}
For $(u,v)\in\mathcal A_k$, the first tuple in \cref{prop:ns} gives
\[
z(u,v)\coloneqq\big(1,\,(\chi u)^k,\,(\chi rv)^k,\,(\chi r(v+1))^k,\,(\chi(u+1))^k\big),
\]
and the second gives the reflection $z^\refl_i=z_{-i}$.
The stationary weights of $z(u,v)$ are proportional to $\big(1,(\chi u)^{k+1},(\chi rv)^{k+1},(\chi r(v+1))^{k+1},(\chi(u+1))^{k+1}\big)$.
Some tuples with $\alpha\ne\beta$ at the chosen origin are cyclic shifts of symmetric laws.
To remove these repetitions, let
\[
\mathcal A_k^*\coloneqq\big\{(u,v)\in\mathcal A_k\colon z_{s-1}(u,v)\ne z_{s+1}(u,v)\text{ for every }s\in\Z_5\big\}.
\]

\begin{theorem}\label{thm:ns-ggm}
Let $k\ge2$.
For every $(u,v)\in\mathcal A_k^*$, the laws $z(u,v)$ and $z^\refl(u,v)$ generate non-free GGMs with least height period $5$ that are invariant under all tree automorphisms.
Two parameter choices generate the same GGM if and only if their boundary laws satisfy $\widetilde z_i=tz_{i+s}$, $i\in\Z_5$, for some $t>0$ and $s\in\Z_5$.
For $k\ge4$, none of these GGMs coincides with a measure from \cref{thm:symmetric-ggm}.
The non-symmetric family contains exactly $2N_k$ distinct GGMs; in particular, it is empty if $N_k=0$, as the numerics in \cref{rem:numerics} suggest.
\end{theorem}

\begin{proof}
If $z_{s-1}=z_{s+1}$, comparing~\cref{eq:cyclic} at $s-1$ and $s+1$ gives $z_{s-2}+z_s=\vartheta z_{s-1}^{1/k}=\vartheta z_{s+1}^{1/k}=z_s+z_{s+2}$, so $z_{s-2}=z_{s+2}$, and the law is reflection-symmetric about $s$.
The converse is immediate.
Therefore $\mathcal A_k^*$ selects exactly the compatible laws without a reflection axis.

\Cref{prop:construction} applies to every such law, and \cref{lem:ident} gives both the equality criterion and the distinctness from the free measure.
Since the existence of a reflection axis is preserved by positive rescaling and cyclic shifts, a law in $\mathcal A_k^*$ cannot generate either symmetric GGM from \cref{thm:symmetric-ggm}.
By \cref{prop:ns}, the parameters in $\mathcal A_k^*$, together with their reflected laws, cover all dihedral orbits without reflection symmetry.
Each such orbit has ten elements and splits into two cyclic orbits of five elements, and \cref{lem:ident} identifies exactly the laws within each cyclic orbit.
Consequently each of the $N_k$ dihedral orbits contributes two distinct GGMs, which gives $2N_k$ in total.
\end{proof}
\subsection{Singularity on the gradient tail}\label{sec:tail}
The observable used in the proof of \cref{lem:ident} does not depend on finitely many gradients.
This gives a stronger form of distinctness.

\begin{proposition}\label{prop:tail-singular}
Let $q\in\N$ and let $z$ and $\widetilde z$ be positive spatially homogeneous $q$-height-periodic boundary laws, possibly constant, with $\nu^z\ne\nu^{\widetilde z}$.
Then $\nu^z$ and $\nu^{\widetilde z}$ are mutually singular on the gradient tail $\sigma$-algebra $\mathcal T^\nabla$.
In particular, for $k\ge4$ the measures $\nu^{z^+}$, $\nu^{z^-}$ and $\nu_\free$ are pairwise mutually singular on $\mathcal T^\nabla$.
\end{proposition}

\begin{proof}
Fix an infinite simple ray $(x_0,x_1,\dots)$ and let $\tau_n$ and $F=(F_j)_{j\in\Z_q}$ be as in the proof of \cref{lem:ident}.
Let $E$ be the event that all $q$ limits defining $F$ exist.
On $E$ let $G$ be the lexicographically smallest\footnote{For two vectors in $\R^q$ the first is lexicographically smaller if, at the first coordinate where they differ, its entry is smaller.  More explicitly, for $a=(a_j)_{j\in\Z_q}\in\R^q$ define
$G(a)\coloneqq\min_{\mathrm{lex}}\big\{(a_{j+s})_{j\in\Z_q}:s\in\Z_q\big\}$.} of the $q$ vectors $(F_{j+s})_{j\in\Z_q}$, $s\in\Z_q$, so that $G$ depends only on the cyclic orbit of $F$; for a probability vector $\pi$ on $\Z_q$ let $G(\pi)$ be defined in the same way.

\emph{The events $E$ and $G$ are $\mathcal T^\nabla$-measurable.}
Let $\Lambda\Subset V$.
Since the ray is simple, there is $N$ with $x_n\notin\Lambda$ for all $n\ge N$, and $\tau_n=\tau_N+\big(h(x_n)-h(x_N)\big)$ for $n\ge N$.
The first $N$ terms do not affect the limits in the definition of $F$, and adding the constant $\tau_N$ modulo $q$ permutes the coordinates of $F$ cyclically.
Hence $E$ and $G$ are functions of $\big(h(x_n)-h(x_N)\big)_{n\ge N}$, which are measurable with respect to both $\sigma(h(x)\colon x\notin\Lambda)$ and $\Fgrad$.
Since $\Lambda$ is arbitrary, $E$ and $G$ are measurable with respect to $\mathcal T\cap\Fgrad=\mathcal T^\nabla$.

\emph{Separation.}
By the proof of \cref{lem:ident}, $\nu^z(E)=1$ and $F=(\pi^z_{j+X_0})_{j\in\Z_q}$ $\nu^z$-almost surely, hence $G=G(\pi^z)$ $\nu^z$-almost surely, and likewise $G=G(\pi^{\widetilde z})$ $\nu^{\widetilde z}$-almost surely.
Indeed, conditional on $X_0=s$, the vector $F$ is the $s$-th cyclic shift of $\pi^z$.  Taking all $q$ cyclic shifts of $F$ gives the same set as taking all $q$ cyclic shifts of $\pi^z$, because addition by $s$ permutes $\Z_q$.  Their lexicographically minimal representatives are therefore equal, independently of $X_0$.

If $G(\pi^z)=G(\pi^{\widetilde z})$, then $\pi^{\widetilde z}$ is a cyclic shift of $\pi^z$, so~\cref{eq:stationary} gives $\widetilde z_i=tz_{i+s}$ for some $t>0$ and $s\in\Z_q$, and~\cref{eq:bl-equivalence} gives $\nu^z=\nu^{\widetilde z}$, a contradiction.
Thus $A\coloneqq E\cap\{G=G(\pi^z)\}\in\mathcal T^\nabla$ satisfies $\nu^z(A)=1$ and $\nu^{\widetilde z}(A)=0$.

For the last statement, take $q=5$ and let $z^0\equiv1$. Then $K_5(i,i\pm1)=1/2$, so the gradients under $\nu^{z^0}$ are independent and uniform on $\{-1,1\}$, and $\nu^{z^0}=\nu_\free$.
By \cref{thm:symmetric-ggm}, the measures $\nu^{z^+}$, $\nu^{z^-}$ and $\nu^{z^0}$ are pairwise distinct. Applying the first assertion of the proposition to each of the pairs $(z^+,z^-)$, $(z^+,z^0)$ and $(z^-,z^0)$ produces, for every pair, an event in $\mathcal T^\nabla$ having probability one under one measure and zero under the other. Therefore, $\nu^{z^+}$, $\nu^{z^-}$ and $\nu^{z^0}=\nu_\free$ are pairwise mutually singular on the gradient tail $\sigma$-algebra $\mathcal T^\nabla$.
\end{proof}

Every GGM has a unique decomposition into extremal GGMs; see~\cite[Theorem~7.26]{Geo11}, applied to the gradient specification as in \cref{def:extremal}.

\begin{corollary}\label{cor:extremal-decomposition}
Let $z$ and $\widetilde z$ be as in \cref{prop:tail-singular}, and let $\nu^z=\int\mu\,w(\d\mu)$ and $\nu^{\widetilde z}=\int\mu\,\widetilde w(\d\mu)$ be decompositions into extremal GGMs.
Then $w$ and $\widetilde w$ are mutually singular.
In particular, for $k\ge4$, the extremal decompositions of $\nu^{z^+}$ and $\nu^{z^-}$ are each mutually singular to the extremal decomposition of the free GGM $\nu_\free$, and to each other.
\end{corollary}
\begin{proof}
Let $A\in\mathcal T^\nabla$ be the separating event constructed in the proof of \cref{prop:tail-singular}.
For every extremal GGM $\mu$, tail triviality gives $\mu(A)\in\{0,1\}$.  The evaluation map $\mu\mapsto\mu(A)$ is measurable on the space carrying the decomposition measures, so
\[
\mathcal E_1\coloneqq\{\mu\colon\mu(A)=1\},\qquad
\mathcal E_0\coloneqq\{\mu\colon\mu(A)=0\}
\]
are disjoint measurable sets.  The barycentre identities for the two extremal decompositions give
\[
1=\nu^z(A)=\int\mu(A)\,w(\d\mu),\qquad
0=\nu^{\widetilde z}(A)=\int\mu(A)\,\widetilde w(\d\mu).
\]
Since $0\le\mu(A)\le1$, the first equality implies $w(\mathcal E_1)=1$, while the second implies $\widetilde w(\mathcal E_0)=1$.  Thus the two decomposition measures are carried by disjoint measurable sets, and hence $w\perp\widetilde w$.

For the last statement, let $k\ge4$ and apply the first assertion to the pairs $(z^+,z^-)$, $(z^+,z^0)$ and $(z^-,z^0)$, where $z^0\equiv1$ is the constant law, whose GGM is $\nu_\free$ by the proof of \cref{prop:tail-singular}.
Thus the decomposition measure of $\nu^{z^\pm}$ is carried by a set of extremal GGMs that is a null set for the decomposition measure of $\nu_\free$.
These components are extremal GGMs and are therefore localised by~\cite[Theorem~2.6]{LT24}.
\end{proof}

\begin{remark}\label{rem:extremal-components}
We do not have an explicit description of the extremal GGMs in the decompositions of $\nu^{z^\pm}$.
By~\cite{LT24} they are localised, and by \cref{lem:normalisability} a normalisable boundary law is never height-periodic.
It is therefore natural to ask whether they are generated by spatially inhomogeneous normalisable boundary laws; compare~\cite{HK21exist} for GGMs on regular trees that are not translation invariant and~\cite{AbHeKuMa24} for infinite-volume states of gradient models on trees with irreducible localisation sets.
We leave this question open.
\end{remark}

\subsection{A continuum of GGMs on the binary tree}\label{sec:binary}

\begin{corollary}\label{cor:binary}
Let $k=2$ and let $z^\varphi$ be as in \cref{prop:q8}.
The GGMs $\nu^{z^\varphi}$, $\varphi\in[0,\pi/4)$, are invariant under all tree automorphisms, pairwise distinct and distinct from $\nu_\free$.
They are pairwise mutually singular, and mutually singular with $\nu_\free$, on $\mathcal T^\nabla$, the decomposition measures in their extremal decompositions are pairwise mutually singular, and none of them is extremal.
\end{corollary}

\begin{proof}
By \cref{prop:q8}(1), every $z^\varphi$ is a positive spatially homogeneous $8$-height-periodic boundary law, and so is the constant law $z\equiv1$, whose GGM is $\nu_\free$.
Invariance follows from \cref{prop:construction}.
By \cref{prop:q8}(2) and since $z^\varphi$ is not constant, no two of these laws differ by a positive factor and a cyclic shift, so \cref{lem:ident} with $q=8$ gives distinctness.
Singularity follows from \cref{prop:tail-singular,cor:extremal-decomposition}, and non-extremality from \cref{thm:nonextremal}.
\end{proof}

\section{Liftability, spreading and non-extremality}\label{sec:nonextremality}

We now show that none of the GGMs found above is extremal.

\subsection{Height Gibbs measures and lifts}\label{sec:lifts}
A probability measure $\mu$ on $(\Omega,\mathcal F)$ is a \emph{height Gibbs measure} if it satisfies the DLR equations for the height specification, that is, for every finite $\Lambda\subset V$ the conditional law of $h_\Lambda$ given $h_{\Lambda^\c}$ is proportional to $\prod_{\langle x,y\rangle\colon\{x,y\}\cap\Lambda\ne\emptyset}Q(h(y)-h(x))$, with the exterior heights fixed.

\begin{definition}\label{def:lift}
A GGM $\nu$ is \emph{liftable} if there is a height Gibbs measure $\mu$ with $\nu=\mu|_{\Fgrad}$.
For an infinite simple ray $(x_0,x_1,\dots)$ let
\[
\tau_n\coloneqq \sum_{m=0}^{n-1}\eta_{(x_m,x_{m+1})}.
\]
The height differences \emph{spread along the ray} if $\nu(\tau_n=r)\to0$ as $n\to\infty$ for every fixed $r\in\Z$.
\end{definition}

\begin{remark}\label{rem:LT}
In~\cite[Definition~2.5]{LT24}, localisation is defined for extremal GGMs through the existence of a height Gibbs lift.
By~\cite[Theorem~2.6(1)]{LT24}, every GGM of the locally uniform homomorphism model on a tree of minimum degree at least three admits such a lift.
If the GGM is extremal in $\Ggrad(\kappa)$, an extremal lift $\mu$ may be chosen, and~\cite[Theorem~2.6(2)]{LT24} then yields $\Var_\mu h(x)\le C_{\mathrm{LT}}$ for every $x\in V$, where $C_{\mathrm{LT}}<\infty$ is independent of
the tree, the vertex $x$, and the extremal Gibbs measure $\mu$.
\end{remark}

\begin{remark}\label{rem:HK-spreading}
The spreading property is the pathwise delocalisation property considered in~\cite[Theorem~4]{HK21coex}, where it is proved for GGMs arising from periodic boundary laws and strictly positive transfer operators.
That result does not apply to the present model, whose transfer operator is the hard-constraint kernel $Q(j)=\1\{j=\pm1\}$.
\end{remark}

\begin{remark}\label{rem:unbounded-lifts}
The restriction to extremal lifts in \cref{rem:LT} is essential.
If $\mu$ is a lift of a GGM $\nu$ with $\Var_\mu h(x)<\infty$, $M\in\N$, and $K$ is independent of $h$ and uniform on $\{0,M\}$, then the law of $h+K$ is again a lift of $\nu$, since the specification commutes with common height shifts, and its variance at $x$ is $\Var_\mu h(x)+M^2/4$.
\end{remark}

\subsection{Spreading and non-extremality for all height periods}\label{sec:spreading}

\begin{theorem}\label{thm:nonextremal}
Let $q\in\N$.
Every GGM obtained in \cref{sec:ggm} from a positive spatially homogeneous $q$-height-periodic boundary law spreads along every infinite simple ray and is not extremal in $\Ggrad(\kappa)$.
\end{theorem}
Such a GGM is also liftable: by~\cite[Theorem~2.6(1)]{LT24}, every GGM of the model admits a height Gibbs lift, since the Cayley tree has minimum degree $k+1\ge3$.

\begin{proof}
Let $\nu$ be the GGM of a positive boundary law $z=(z_i)_{i\in\Z}$ with $z_{i+q}=z_i$.

\emph{Step 1: the chain along a ray.}
Fix an infinite simple ray $(x_0,x_1,\dots)$ and let $\tau_0\coloneqq0$ and $\tau_n\coloneqq\sum_{j=0}^{n-1}\eta_{(x_j,x_{j+1})}$ for $n\ge1$.
Let $H_0\in\{0,\dots,q-1\}$ be the representative of the initial residue, with law $\pi$ from~\cref{eq:stationary}, and let $H_n\coloneqq H_0+\tau_n$.
Then $(H_n)$ is a nearest-neighbour Markov chain on $\Z$ with transition kernel
\[
P(i,j)=\frac{\1\{\abs{i-j}=1\}\,z_j}{z_{i-1}+z_{i+1}},
\]
so that $P^+_i\coloneqq P(i,i+1)=z_{i+1}/(z_{i-1}+z_{i+1})$ and $P^-_i\coloneqq P(i,i-1)=z_{i-1}/(z_{i-1}+z_{i+1})$ satisfy $P^+_i,P^-_i>0$ and $P^+_i+P^-_i=1$.
We write $\P$ for the law of this chain with the above initial distribution and $\P_i$ for its law started at $i$.
Its displacement $H_n-H_0=\tau_n$ has the law of $\tau_n$ under $\nu$.

Let $m_i\coloneqq z_i(z_{i-1}+z_{i+1})$ and $\omega_i\coloneqq z_iz_{i+1}$. 
Then $m_iP_i^+=\omega_i=m_{i+1}P^-_{i+1}$ and $m_iP_i^-=\omega_{i-1}$.
Thus $m$ is a reversible invariant measure, and $\omega_i$ is the conductance of the edge $\{i,i+1\}$.
All these quantities are strictly positive and $q$-periodic, and the stationary distribution of the residue chain is $\pi_i=m_i/Z_z$, $0\le i<q$, with $Z_z=\sum_{i=0}^{q-1}m_i$.

The chain $(H_n)$ need not be a martingale.
We therefore introduce the increasing function $s\colon\Z\to\R$ with $s(0)=0$ and $s(i+1)-s(i)=\omega_i^{-1}$.
It satisfies $Ps=s$, since
\[
(Ps)(i)-s(i)=P^+_i\big(s(i+1)-s(i)\big)+P^-_i\big(s(i-1)-s(i)\big)=\frac{P^+_i}{\omega_i}-\frac{P^-_i}{\omega_{i-1}}=\frac1{m_i}-\frac1{m_i}=0 .
\]
By positivity and periodicity, $d_-\coloneqq\min_{0\le i<q}\omega_i^{-1}>0$ and $d_+\coloneqq\max_{0\le i<q}\omega_i^{-1}<\infty$.
Hence $s(i)=\sum_{j=0}^{i-1}\omega_j^{-1}\ge id_-$ and $s(-N)=-\sum_{j=-N}^{-1}\omega_j^{-1}\le-Nd_-$ for $i,N>0$, so $s(i)\to\pm\infty$ as $i\to\pm\infty$.
Let $b\coloneqq\frac1q\sum_{i=0}^{q-1}\omega_i^{-1}>0$.
Periodicity gives $s(i+q)-s(i)=qb$, hence $s(i)=bi+\psi_i$, where $\psi_i\coloneqq s(i)-bi$ is $q$-periodic and bounded.
Let $R\coloneqq\max_{0\le i<q}\abs{\psi_i}$.

Let $M_n\coloneqq s(H_n)$ and $\mathcal F_n\coloneqq\sigma(H_0,\dots,H_n)$.
Since $\abs{H_n}\le n+q-1$ and $\abs{s(i)}\le d_+\abs{i}$, we have $\abs{M_n}\le d_+(n+q-1)$, so $M_n$ is integrable.
Since $(H_n)$ is a Markov chain and $Ps=s$, we have $\E[M_{n+1}\lvert\mathcal F_n]=(Ps)(H_n)=M_n$, so $(M_n)$ is a martingale.

\emph{Step 2: recurrence.}
For integers $u<i<v$ let $t_j\coloneqq\inf\{n\ge0\colon H_n=j\}$.
Optional stopping for the martingale $(M_n)$ at the almost surely finite exit time $t_u\wedge t_v$ from $(u,v)$ gives, as for the gambler's ruin~\cite[Section~2.1]{LP17},
\[
\P_i(t_u<t_v)=\frac{s(v)-s(i)}{s(v)-s(u)}.
\]
Since $s(v)\to\infty$ as $v\to\infty$, we get $\P_i(t_u<\infty)=1$ for all $u<i$, and since $s(u)\to-\infty$ as $u\to-\infty$, in the same way $\P_i(t_v<\infty)=1$ for all $v>i$.
Hence the irreducible chain $(H_n)$ is recurrent.

\emph{Step 3: null recurrence.}
The reversible weights have infinite total mass, since they are strictly positive and periodic: $\min_im_i>0$ and $\sum_{i\in\Z}m_i=\infty$.
Suppose that $a=(a_i)_{i\in\Z}$ is an invariant probability distribution, so that $a_i=a_{i-1}P^+_{i-1}+a_{i+1}P^-_{i+1}$.
The probability current $J_i\coloneqq a_iP_i^+-a_{i+1}P^-_{i+1}$ satisfies, by $P^+_i+P^-_i=1$,
\[
J_{i-1}-J_i=a_{i-1}P^+_{i-1}+a_{i+1}P^-_{i+1}-a_i=0,
\]
so $J_i=J$ is constant.
Since $\sum_ia_i=1$, we have $a_i\to0$ and hence $J_i\to0$ as $i\to\infty$.
Therefore $J=0$ and $a_iP_i^+=a_{i+1}P^-_{i+1}$.
Comparison with $m_iP_i^+=m_{i+1}P^-_{i+1}$ gives $a_i/m_i=a_{i+1}/m_{i+1}$, so $a_i=Am_i$ for some $A>0$, which contradicts $\sum_im_i=\infty$.
The chain is irreducible and recurrent without invariant probability distribution, hence null recurrent; see~\cite[Section~21.3]{LP17}.

\emph{Step 4: spreading.}
The chain has period $2$, so we pass to the two-step chain $P^2$ on the even sites $2\Z$.
It is irreducible, aperiodic since $P^2(i,i)>0$, and recurrent by Step~2.
It has no invariant probability distribution: if $a$ were one, then $aP$ would be an invariant probability distribution of $P^2$ on $2\Z+1$, and $(a+aP)/2$ one of $P$, contradicting Step~3.
Hence $P^2$ is null recurrent on $2\Z$, and the convergence theorem for irreducible, aperiodic, null-recurrent chains~\cite[Section~21.4]{LP17} gives $P^{2n}(i,j)\to0$ for $i,j\in2\Z$.
The same argument applies on $2\Z+1$, and $P^{2n+1}(i,j)=P^+_iP^{2n}(i+1,j)+P^-_iP^{2n}(i-1,j)\to0$.
Thus $P^n(i,j)\to0$ for all $i,j\in\Z$.
Since $H_0$ has law $\pi$ on $\{0,\dots,q-1\}$, for every fixed $m\in\Z$ we have
\[
\nu(\tau_n=m)=\sum_{i=0}^{q-1}\pi_iP^n(i,i+m)\longrightarrow0 .
\]
Since the ray was arbitrary, spreading holds along every infinite simple ray.

\emph{Step 5: the displacement has mean zero.}
Let $Y_n\coloneqq H_n\bmod q$.  Since $P^+_i$ and $P^-_i$ are $q$-periodic,
for every $i\in\{0,\dots,q-1\}$,
\[
\P(H_{n+1}-H_n=r\lvert Y_n=i)
   =P^+_i\1\{r=1\}+P^-_i\1\{r=-1\}.
\]
Consequently,
$\E[H_{n+1}-H_n\lvert Y_n=i]=P^+_i-P^-_i$.
The residue chain starts in its stationary distribution, so $\P(Y_n=i)=\pi_i$ for all $n\ge0$.
Hence, with indices of $\omega$ modulo $q$, we obtain
\[
\E[H_{n+1}-H_n]=\sum_{i=0}^{q-1}\pi_i(P^+_i-P^-_i)=\frac1{Z_z}\sum_{i=0}^{q-1}(\omega_i-\omega_{i-1})=0,
\]
and $\E_\nu[\tau_n]=\sum_{j=0}^{n-1}\E[H_{j+1}-H_j]=0$.
Since $\abs{\tau_n}\le n$, we have $\Var_\nu(\tau_n)=\E_\nu[\tau_n^2]$.

\emph{Step 6: the displacement variance diverges.}
Let $\Delta_j\coloneqq M_{j+1}-M_j$.
An upward step gives $\Delta_j=\omega_{H_j}^{-1}$ and a downward step gives $\Delta_j=-\omega_{H_j-1}^{-1}$, so $d_-\le\abs{\Delta_j}\le d_+$.
For $r<s$, the increment $\Delta_r$ is $\mathcal F_{r+1}$-measurable and hence $\mathcal F_s$-measurable, whereas the martingale property gives $\E[\Delta_s\lvert\mathcal F_s]=0$.  Therefore
$\E[\Delta_r\Delta_s]
=\E\big[\Delta_r\,\E[\Delta_s\lvert\mathcal F_s]\big]=0.$
 Using the vanishing cross terms gives the following 
\[
\E\big[(M_n-M_0)^2\big]=\sum_{j=0}^{n-1}\E[\Delta_j^2]\ge nd_-^2 .
\]
By $s(i)=bi+\psi_i$ and $H_n-H_0=\tau_n$ we have $M_n-M_0=b\tau_n+\psi_{H_n}-\psi_{H_0}$, and the triangle inequality in $L^2(\P)$ yields $d_-\sqrt n\le b\norm{\tau_n}_{L^2(\P)}+2R$.
Since $\norm{\tau_n}_{L^2(\P)}^2=\E_\nu[\tau_n^2]$, Step~5 gives
\begin{equation}\label{eq:varbound}
\Var_\nu(\tau_n)\ge\frac{\big(\max\{d_-\sqrt n-2R,0\}\big)^2}{b^2}\longrightarrow\infty .
\end{equation}

\emph{Step 7: non-extremality.}
Suppose that $\nu$ is extremal in $\Ggrad(\kappa)$.
By~\cite[Definition~2.5 and Theorem~2.6]{LT24}, it admits an extremal lift $\mu$ with $\Var_\mu h(x)\le C_{\mathrm{LT}}$ for every vertex $x$.
Since $\mu$ has gradient law $\nu$,
\[
\Var_\nu(\tau_n)=\Var_\mu\big(h(x_n)-h(x_0)\big)\le\Big(\sqrt{\Var_\mu h(x_n)}+\sqrt{\Var_\mu h(x_0)}\Big)^2\le4C_{\mathrm{LT}},
\]
which contradicts~\cref{eq:varbound}.
\end{proof}

\begin{remark}\label{rem:lifts-nonextremal}
No height Gibbs lift $\mu$ of a GGM $\nu$ as in \cref{thm:nonextremal} is extremal.
Indeed, an extremal height Gibbs measure is trivial on $\mathcal T$~\cite[Theorem~7.7]{Geo11}, so $\nu=\mu|_{\Fgrad}$ would be trivial on $\mathcal T^\nabla=\mathcal T\cap\Fgrad$, that is, extremal by \cref{def:extremal}.
\end{remark}

\begin{remark}\label{rem:compact}
As~\cite[Remark~2.7]{LT24} illustrates with the free GGM, liftability and spreading can hold for the same $\nu$, since non-extremal lifts may mix different mean profiles.
\Cref{thm:nonextremal} establishes the corresponding facts for the height-periodic measures.
\end{remark}

\subsection{Diffusivity and consequences}\label{sec:all-periods}
\Cref{prop:ns} parametrises the solutions of the system~\cref{eq:reduced}; only those parameters that also satisfy the full system~\cref{eq:five} define GGMs.
\Cref{thm:nonextremal} applies in particular to the symmetric and non-symmetric laws of \cref{thm:symmetric-ggm,thm:ns-ggm}.
By \cref{prop:small-periods}, for $q\le4$ it concerns only the free GGM.

The proof of \cref{thm:nonextremal} also yields the diffusion coefficient explicitly.
For a positive $q$-periodic $z$ let
\[
A_z\coloneqq\sum_{i=0}^{q-1}z_iz_{i+1},\qquad B_z\coloneqq\sum_{i=0}^{q-1}\frac{1}{z_iz_{i+1}}.
\]

\begin{corollary}\label{cor:diffusivity}
Let $q\in\N$, let $z=(z_i)_{i\in\Z}$ be a strictly positive spatially homogeneous boundary law with $z_{i+q}=z_i$, and let $\nu^z$ be the GGM of \cref{prop:construction}.
Then, along every infinite simple ray $(x_0,x_1,\dots)$, the displacement $\tau_n=h(x_n)-h(x_0)$ satisfies
\begin{equation}\label{eq:diffusivity}
\E_{\nu^z}[\tau_n]=0,\qquad\lim_{n\to\infty}\frac1n\Var_{\nu^z}(\tau_n)=\frac{q^2}{A_zB_z}>0 .
\end{equation}
\end{corollary}

\begin{proof}
We use the notation of the proof of \cref{thm:nonextremal}; the mean is computed in Step~5.
Since the residue chain is stationary, and $\pi_iP^+_i=\omega_i/Z_z$ and $\pi_iP^-_i=\omega_{i-1}/Z_z$, the increments of Step~6 satisfy, for every $j\ge0$,
\[
\E[\Delta_j^2]=\sum_{i=0}^{q-1}\pi_i\big(P^+_i\omega_i^{-2}+P^-_i\omega_{i-1}^{-2}\big)=\frac{2B_z}{Z_z}=\frac{B_z}{A_z},
\]
where $Z_z=\sum_{i=0}^{q-1}z_i(z_{i-1}+z_{i+1})=2A_z$.
By orthogonality of the increments, $\E[(M_n-M_0)^2]=nB_z/A_z$.
Moreover $b\tau_n=(M_n-M_0)-(\psi_{H_n}-\psi_{H_0})$ with $\abs{\psi_{H_n}-\psi_{H_0}}\le2R$ and $b=B_z/q$, so the triangle inequality in $L^2(\P)$ gives
\[
\lim_{n\to\infty}\frac1n\E_{\nu^z}[\tau_n^2]=\frac{1}{b^2}\,\frac{B_z}{A_z}=\frac{q^2}{A_zB_z}.
\]
Since $\E_{\nu^z}[\tau_n]=0$, this is~\cref{eq:diffusivity}.
The period $q$ need not be the least height period of $z$.
\end{proof}

For the present specification, every extremal GGM $\nu$ satisfies
\begin{equation*}
\sup_{x,y\in V}\Var_\nu\big(h(y)-h(x)\big)\le4C_{\mathrm{LT}}
\end{equation*}
by the argument of Step~7 in the proof of \cref{thm:nonextremal}.
Thus a sufficient way to obtain an extremal GGM from a boundary law is to construct a normalisable boundary law in the sense of~\cref{eq:norm} and to verify tail triviality of the associated height Gibbs measure: normalisability provides the height lift, and tail triviality provides extremality.
By \cref{lem:normalisability}, every strictly positive boundary law satisfying~\cref{eq:norm} lies outside the class of height-periodic laws, since for a height-periodic law the sum in~\cref{eq:normcrit} is taken over a periodic positive sequence.

\section*{Declaration on the use of AI tools}
Generative AI was used in the preparation of this paper as follows.
The authors take full responsibility for the content and have reviewed all AI-assisted text and computations.

\emph{ChatGPT (OpenAI).} In response to questions raised among the co-authors, ChatGPT generated first drafts of the following passages, which the authors then incorporated into the manuscript: the spectral explanation of the threshold $q=5$ in \cref{rem:spectral}; the discussion of identifiability in \cref{sec:identification}, including \cref{lem:ident} and its proof; and the discussion of height Gibbs lifts in \cref{sec:lifts}, including \cref{def:lift}, \cref{rem:LT,rem:HK-spreading}, the example of lifts with unbounded variance, and the statement of \cref{thm:nonextremal} for $q=5$.
Apart from these passages, the mathematical content of the paper, including all other results, proofs and the numerical study, was developed and first written up by the authors without the use of generative AI.

\emph{Claude (Anthropic).} The authors used Claude for the following tasks. (1) \emph{Editing and checking.} Proofreading of statements and proofs and a symbolic verification of the polynomial identities in the proof of \cref{prop:symmetric} as well as in the numerical search reported in \cref{rem:numerics}.
(2) \emph{Drafting.} The proof of \cref{prop:construction}, expanded from a sketch in the manuscript; the justification of the ordering of $a_\pm$ and $c_\pm$ in the proof of \cref{thm:symmetric-ggm}; and the formulations in \cref{rem:numerics}, in the paragraph following \cref{lem:summability} and in \cref{sec:all-periods}; and \Cref{fig:fuzzy,fig:laws} together with the underlying computations; the simplification of the manuscript to the locally uniform model; \cref{sec:tail}; the extension of \cref{thm:nonextremal} to all height periods together with the proof of \cref{cor:diffusivity}; the explicit family of period-eight solutions in \cref{prop:q8}; the formulation and proofs of \cref{prop:q8,cor:binary} and the numerical computations in \cref{rem:higher-q} were drafted with Claude. The summary in \cref{tab:results} and \cref{rem:lifts-nonextremal} were also drafted with Claude.

\section*{Acknowledgements}
B.~Jahnel received support from the Leibniz Association within the Leibniz Junior Research Group on \emph{Probabilistic Methods for Dynamic Communication Networks} as part of the Leibniz Competition (grant no.~J105/2020), and from the Deutsche Forschungsgemeinschaft through DFG Project no.~P27 within the SPP~2265. BJ used Claude and ChatGPT through scientific licences provided by Anthropic and OpenAI.
The work of U.~A.~Rozikov was partially supported by the fundamental project FL-11525098712 of the Agency of Innovative Development at the Ministry of Education and Science of Uzbekistan.

\raggedbottom
\bibliographystyle{amsplain}
{\hbadness=2000
\bibliography{refs}}

\end{document}